\let\ORIlabel\label
\let\ORIrefstepcounter\refstepcounter
\AddToHook{package/hyperref/before}{
   \let\label\ORIlabel 
   \let\refstepcounter\ORIrefstepcounter}
\documentclass{siamart220329}

\usepackage{amssymb}
\usepackage{amsmath}
\usepackage{mathrsfs}
\usepackage[noend]{algpseudocode}
\usepackage{algorithmicx,algorithm}
\usepackage{booktabs}
\usepackage{color}
\newif\ifshowrevisions
\showrevisionstrue
\DeclareRobustCommand{\rev}[1]{\ifshowrevisions{\color{black}#1}\else#1\fi}
\DeclareRobustCommand{\revred}[1]{\ifshowrevisions{\color{black}#1}\else#1\fi}
\usepackage{ulem}

\usepackage{tabularx}
\usepackage{graphicx}
\usepackage{subfig}       

\usepackage{lipsum,amsfonts}
\usepackage{enumitem}
\usepackage{tikz}
\usepackage{pgfplots}

\newtheorem{example}{{Example}} 

\newtheorem{mytheorem}{{Theorem}} [section]
\newtheorem{myproposition}{Proposition}[section]

\newtheorem{mycorollary}{{Corollary}} [section]
\newtheorem{mydefinition}{{Definition}} [section]
\newtheorem{remark}{Remark} [section] 

\usepackage{cleveref}   

\newcommand{\assign}{:=}

\newcommand{\tmmathbf}[1]{\ensuremath{\boldsymbol{#1}}}
\newcommand{\tmop}[1]{\ensuremath{\operatorname{#1}}}
\newcommand{\tmstrong}[1]{\textbf{#1}}

\newcommand{\dx}{\mathrm{dx}}

\newenvironment{numericalrevision}{\par\begingroup\ifshowrevisions\color{black}\fi}{\par\endgroup}
\begin{document}
\title{A unified Onsager framework for structure-preserving discretizations of dissipative systems}

\author{
  Xianmin Xu 
  \thanks{ 
State Key Laboratory of Mathematical Sciences, Academy of Mathematics and Systems Science, Chinese Academy of Sciences, Beijing 100190, China (\email{xmxu@lsec.cc.ac.cn}).
  }
  }
\maketitle

\begin{abstract}
In this work, we present a unified framework for structure-preserving schemes for dissipative systems via the Onsager variational principle. For gradient-flow systems involving conserved and nonconserved variables, suitable approximations of the energy rate and dissipation functional recover several widely used methods, including convex-splitting, stabilized, discrete variational derivative, and auxiliary-variable schemes. Their variational formulations provide a common basis for analyzing unconditionally energy stability and mass conservation. We further derive variational formulations for backward differentiation formula and Runge–Kutta methods. The former yield dissipation estimates for a modified energy, while the latter lead to an explicit matrix condition sufficient for energy stability. Combining this condition with the classical Runge–Kutta order conditions, we construct high-order diagonally implicit schemes whose variational realizations dissipate the original energy. Numerical experiments  demonstrate the expected temporal accuracy and illustrate the energy dissipation and mass conservation properties.
\end{abstract}

\section{Introduction}

{Energy dissipation determines the evolution dynamics in many physical systems, from phase separation and diffusion to the relaxation of complex fluids. A numerical approximation should reproduce this basic mechanism while resolving the dynamics accurately. For systems with conserved variables, it must also respect the associated conservation laws. These requirements become particularly important in long-time simulations, where a large time stepsize is required for efficiency.
Energy-stable time discretizations address this issue by retaining a discrete dissipation law, and unconditional energy stability removes a time-step restriction associated with that law.
}

{Recently, significant work has been devoted to developing complementary approaches to energy-stable discretization. For example, convex-splitting methods exploit the decomposition of an energy into convex and concave parts~\cite{eyre1998unconditionally,shen2012second}, while stabilized schemes introduce suitable correction terms~\cite{shen2010numerical,feng2013stabilized}. Discrete variational derivative (DVD) methods reproduce an energy-difference identity at the discrete level~\cite{du1991numerical,furihata1999finite,matsuo2001dissipative,huang2025high}. Invariant energy quadratization (IEQ) and scalar auxiliary variable (SAV) methods reformulate the energy using additional variables, leading to schemes with dissipation laws for modified energies~\cite{yang2016linear,zhao2017numerical,shen2018scalar,shen2019new}. Minimizing-movement methods, including the Jordan--Kinderlehrer--Otto (JKO) scheme in the Wasserstein setting, instead formulate each time step as a variational problem~\cite{degiorgi1993new,jordan1998variational,ambrosio2005gradient}.}

Although these methods share the same objective of retaining the dissipative structure of the continuous evolution, they differ in their treatment of the energy, dissipation, and constraints. Derivations and stability proofs are often tailored to individual discretizations, making their common structure less apparent. This diversity raises an important methodological question: {\it can these schemes be derived and analysed in a unified way}? If so, one may use the same methodology to design new structure-preserving methods for more complicated systems, analogous to the case for Hamiltonian systems~
\cite{hairer2000long,marsden2001discrete,feng2010symplectic}.

{To answer the question, the Onsager variational principle provides a natural starting point. In the linear-response regime, it characterizes dissipative evolution through minimization of the Rayleighian, the sum of the dissipation functional and the rate of change of the free energy~\cite{Onsager1931,Onsager1931a,Doi2011}. Conservation laws enter as constraints linking rates of change to fluxes. This formulation connects thermodynamic modeling with optimization and has been used extensively in soft-matter models~\cite{DoiSoft,Doi2011}. Its variational structure also supports reduced descriptions and numerical approximations~\cite{Doi2015,XuXianmin2016,doi2019application,LuXu2021Wetting,Xu2023MovingFiniteElement}.}

{In recent work, Chen, Liu, and Xu~\cite{chen2025onsager} used the Onsager principle to derive first-order energy-stable minimizing-movement methods for dissipative systems with conserved or nonconserved variables. That approach formulates a time step as a constrained minimization problem and derives energy dissipation and mass conservation from that formulation. The present work presents essential improvements in two directions: it brings the above-mentioned classical energy-stable schemes into a common discrete Onsager formulation, and it generalizes this approach to higher-order multistep and multistage time discretizations. The main aim is to discover the fundamental connections among various discretization choices and their use in constructing higher-order Runge--Kutta (RK) schemes.}

{Higher-order energy-stable methods have themselves received considerable attention. Relevant developments include auxiliary-variable and Lagrange-multiplier formulations~\cite{gong2020arbitrarily,cheng2020new,cheng2020global}, variational extrapolation and energy-stable Runge--Kutta methods~\cite{zaitzeff2020variational,zaitzeff2021high,liao2024original,wang2025unified,huang2025high}. In particular, the variational schemes of Zaitzeff, Esedo\u{g}lu, and Garikipati provide an important precedent for combining stage minimization with high-order accuracy. Against this background, our analysis for RK schemes presents an explicit matrix form of the energy-stability condition in Onsager coordinates and uses it together with the classical order conditions to construct new schemes.}

{In this work we consider a general system containing both conserved and nonconserved variables. We first show that suitable discretizations of the rate of change of the energy and the dissipation functional yield the JKO, convex-splitting, stabilized, DVD, SAV, and IEQ schemes within a common OVP framework. This variational formulation also provides a unified approach to analyzing energy stability and mass conservation.}
We further extend the framework to higher-order time discretizations. For BDF-type schemes, we derive a variational formulation and establish stability with respect to a modified energy and dissipation functional.
For RK methods, the multistage formulation yields a sufficient matrix condition for unconditional energy-stability properties. Combining this condition with the Butcher order conditions gives new singly diagonally implicit Runge--Kutta (SDIRK) and diagonally implicit Runge--Kutta (DIRK) schemes of orders two, three, and four. Higher-order schemes can also be developed in this approach. When the original energy is used in the stage objectives, their variational realizations satisfy an original-energy dissipation law.

{This work focuses on temporal discretization. Spatial discretization may be based on standard finite-element, finite-difference, or spectral methods, or on nonlinear approximations such as neural networks. In the latter case, the variational formulation provides a natural choice of loss function.}

{The paper is organized as follows. Section 2 introduces the Onsager variational principle. Section 3 develops a common framework for first-order structure-preserving schemes. Sections 4 and 5 extend the framework to BDF-type and RK-type schemes, respectively; Section 5 also presents examples of the energy stable SDIRK and DIRK schemes. Section 6 reports numerical experiments, and Section 7 concludes the paper.}

\section{The Onsager principle and gradient flow systems}
%

The Onsager principle is a fundamental law in thermodynamics \cite{Onsager1931,Onsager1931a,DoiSoft}. It can be used to derive mathematical models for the evolution of many dissipative systems. In the following, we describe it in more detail for a general system.

Suppose that $\tmmathbf{u}=(u_1, u_2, \cdots, u_s)$ is a set of variables characterizing a dissipative system defined in a domain $\Omega$. Usually, each $u_i$ is a function of space and time. There may be some \rev{conserved variables} $u_{s_1+1}, \cdots, u_s$, satisfying
\begin{equation}\label{e:conserve}
\partial_t u_{i} + \nabla \cdot  \mathbf{j}_i=0, \qquad i=s_1+1,\cdots,s.
\end{equation}
Here $\mathbf{j}_i$ is the flux with respect to the $i$-th \rev{conserved variable}.
We suppose that the system is closed, so that the no-flux boundary condition $\mathbf{j}_i \cdot \mathbf{n}=0$ is imposed on $\partial\Omega$, where $\mathbf{n}$ is the unit outer normal vector on the boundary.

%
Let $V$ be an appropriate admissible function space for the unknown functions $\tmmathbf{u}$ and $\mathbf{j}_i$. We suppose that the no-flux condition $\mathbf{j}_i \cdot\mathbf{n}=0$ on $\partial\Omega$ is imposed implicitly in the definition.  For simplicity in notations, we denote $\tmmathbf{j}=(\mathbf{j}_{s_1+1}^T,\cdots,\mathbf{j}_s^T)^T$ hereinafter and  set
$(\tmmathbf{u}, \tmmathbf{j}) \in V$.

For a dissipative system, the evolution of the system is driven by the generalized force, which is proportional to the negative gradient of the free energy. Let the free energy be a functional depending on these variables, denoted as $\mathcal{E}(\tmmathbf{u})$. The dissipation functional $\Phi$ is defined as half of the dissipation rate of the energy in the system. In the linear response regime, it is a quadratic functional with respect to the time derivative $\partial_t u_i$ (for non\rev{conserved variables}) and the flux $\mathbf{j}_i$. For simplicity, we assume $\Phi$ is given by
\begin{equation}\label{e:dissFun}
\Phi(\partial_t {\tmmathbf{u}},\tmmathbf{j})=\sum_{i=1}^s\int_\Omega \frac{\xi_i}{2} \partial_t{u}_i^2 \dx +\sum ^{s}_{i=s_1+1}\int_{\Omega} 
\frac{1}{2M_i} |\mathbf{j}_i|^2 \dx.
\end{equation}
Here $\xi_i>0$ ($i=1,\cdots,s_1$) are friction coefficients and $M_i>0$ ($i=s_1+1,\cdots, s$) are mobility coefficients. All of them are physical parameters of the system.

Then the Rayleigh functional is defined as
\begin{equation}\label{e:Rayleigh}
\mathcal{R}(\tmmathbf{u};\partial_t{\tmmathbf{u}},\tmmathbf{j})=\Phi(\partial_t{\tmmathbf{u}},\tmmathbf{j})+\partial_t{\mathcal{E}}(\tmmathbf{u};\partial_t{\tmmathbf{u}}),
\end{equation}
where $\partial_t{\mathcal{E}}(\tmmathbf{u};\partial_t{\tmmathbf{u}})$ denotes the time derivative of the energy functional.

The Onsager principle states that the evolution equation of the system can be derived by minimizing the Rayleigh functional with respect to $\partial_t u_i$ and $\mathbf{j}_i$, subject to the constraint \eqref{e:conserve}, i.e.
\begin{equation}\label{e:Onsager}
\begin{aligned}
&\min_{\partial_t {\tmmathbf{u}},\tmmathbf{j}} \mathcal{R}\\
&\text{s.t.}\quad  \partial_t u_{i} + \nabla \cdot  \mathbf{j}_i=0, \qquad i=s_1+1,\cdots,s.
\end{aligned}
\end{equation}
Since the Rayleigh functional is convex with respect to $\partial_t u_i$ and $\mathbf{j}_i$, it has a unique minimizer, which satisfies the following Euler--Lagrange equation:
\begin{equation}\label{e:PDEsystem}
\left\{
\begin{aligned}
& \xi_i \partial_t u_i 
+\frac{\delta \mathcal{E}}{\delta u_i}=0, \qquad  i=1,\cdots,s_1;\\
&   \partial_t u_{i} + \nabla \cdot  \mathbf{j}_i=0,\quad \mathbf{j}_i=-M_i \nabla \frac{\delta \mathcal{E}}{\delta u_i}  \qquad i=s_1+1,\cdots,s.
\end{aligned}
\right.
\end{equation}

%

\begin{myproposition}
Let $(\tmmathbf{u},\tmmathbf{j})\in {V}$ be the solution of \eqref{e:Onsager}; then we have the following energy dissipation relation and mass conservation properties:
\begin{align}
&\frac{d \mathcal{E}(\tmmathbf{u})}{dt}=-2\Phi(\partial_t{\tmmathbf{u}},\tmmathbf{j})\le 0, \label{e:energyDecay} \\
&\frac{d}{d t}\int_{\Omega} u_i \dx =0, \qquad i=s_1+1,\cdots, s. \label{e:massConserv}
\end{align}
\end{myproposition}
\begin{proof}
From the optimization problem~\eqref{e:Onsager}, it is easy to see that
\[
\mathcal{R}(\partial_t\tmmathbf{u},\tmmathbf{j})\leq \mathcal{R}( \mathbf{0},\tmmathbf{0})=0.
\]
This leads to the energy dissipation relation \eqref{e:energyDecay}. The mass conservation property~\eqref{e:massConserv} \rev{follows} from the constraint in \eqref{e:Onsager}.
Integrating the equation over $\Omega$ and integrating by parts yields
\begin{align*}
\frac{d}{dt}\int_{\Omega} u_i  \dx&= \int_{\Omega} \partial_t u_i \dx=-\int_{\Omega} \nabla\cdot \mathbf{j}_i \dx\\
&=-\int_{\partial \Omega}  \mathbf{j}_i \cdot\mathbf{n} \,\mathrm{d}S =0.
\end{align*} 
Here we have used the fact that $\mathbf{j}_i \cdot\mathbf{n}=0$ on $\partial\Omega$.
\end{proof}

The system~\eqref{e:PDEsystem} covers many typical partial differential equations, including the Allen--Cahn equation and the Cahn--Hilliard equation, as described below.

\quad{\tmstrong{Example 1}}: {\it Allen--Cahn equation.}
Suppose that the unknown is a scalar function $u$. Let the energy be
\begin{equation}\label{e:ACEnergy} \mathcal{E} = \int_{\Omega} \frac{\alpha}{2} | \nabla u |^2 + F (u)
   \tmop{dx}+\int_{\Gamma}\gamma(u) \tmop{ds} 
\end{equation} 
where $F (u)$ is the free energy density and $\gamma(u)$ is the interface energy density. 
Suppose that the energy dissipation functional is 
\begin{equation} \label{e:ACDissip}
\Phi=\int_{\Omega} \frac{\xi}{2}(\partial_t u)^2 \tmop{dx} +\int_{\Gamma}\frac{\tilde{\xi}}{2}(\partial_t u)^2 \tmop{ds}
\end{equation} 
\rev{Note that} we also consider the surface energy and the dissipation on the boundary $\Gamma=\partial\Omega$. 
By applying the Onsager principle to the system, we can derive the Allen--Cahn equation with a dynamic boundary condition
\begin{equation}
\label{e:AC}
\left\{
\begin{aligned}
 &\xi \frac{\partial u}{\partial t} = \alpha \Delta u - F' (u) \qquad \hbox{in } \Omega;\\
 &\tilde{\xi}\frac{\partial u}{\partial t}=\alpha\partial_n u-\gamma'(u), \qquad \hbox{on } \partial\Omega.
\end{aligned}
\right.
\end{equation}

\quad{\tmstrong{Example 2}}: {\it Cahn--Hilliard equation.}
The Allen--Cahn equation is for a nonconserved system in the sense that the integral of $u$ is not conserved. If $u$ is a conserved variable satisfying
$$
\partial_t u+\nabla\cdot\mathbf{j}=0,  \quad \hbox{in }\Omega;   \qquad \mathbf{j}\cdot\mathbf{n}=0,  \quad \hbox{on }\partial\Omega.
$$
Here $\mathbf{j}$ is the flux associated with $u$. We suppose that the free energy is the same as in \eqref{e:ACEnergy}. The energy dissipation is assumed to be
\[
\Phi(\mathbf{j},u)=\int_{\Omega}\frac{|\mathbf{j}|^2}{2M} \tmop{dx} + \int_{\Gamma}\frac{\tilde{\xi}}{2}(\partial_t u)^2 \tmop{ds}.
\]
Using the Onsager principle, we derive
\begin{equation}\label{e:CH}
\left\{
\begin{aligned}
&  \frac{\partial u}{\partial t}  =  M \Delta \mu,\quad
  \mu =  - \alpha \Delta u + F' (u) \qquad \hbox{in }\Omega;\\
 &\nabla \mu\cdot\mathbf{n}=0, \quad \tilde{\xi}\frac{\partial u}{\partial t}=\alpha\partial_n u-\gamma'(u), \qquad \hbox{on } \Gamma.
\end{aligned}
\right.
\end{equation}
This is the Cahn--Hilliard equation with a dynamic boundary condition, which can be used to describe dynamic wetting problems\cite{chen2014analysis}.

\section{\rev{First-order time discretization schemes}}
\rev{This section derives several well-known numerical schemes by discretizing the Rayleigh functional. The common variational formulation also simplifies the analysis of their energy dissipation properties.}

\subsection{\rev{Discretization using the Onsager principle}}
%
%
We partition the time interval $[0,T]$ by
$$
0=t_0<t_1<\cdots<t_N=T.
$$
Let $\tau=t_k-t_{k-1}=T/N$ denote the time step size.
We consider a temporal discretization of the Rayleigh functional by a simple finite-difference method.
Let $\tmmathbf{u}^k$ denote the solution at time $t=t_k$, which has already been computed. We derive a numerical scheme to compute the solution $\tmmathbf{u}^{k+1}$.

We first consider the discretization of the energy dissipation functional. For $\partial_t u_i$, we use a backward finite-difference approximation
$$\partial_t u_i(t_{k+1})\approx D_1 u_i^{k+1}= \frac{u_i^{k+1}-u_i^k}{\tau},\qquad i=1,\cdots,s.$$
With this notation, we discretize the conservation equations at $t_{k+1}$ as follows:
$$
D_1 u_i^{k+1} +\nabla\cdot \mathbf{j}_i^{k+1}=0, \qquad i=s_1+1,\cdots,s.
$$
The discrete dissipation functional is given by
$$
\Phi_\tau(\tmmathbf{u}^{k};\tmmathbf{u}^{k+1},\tmmathbf{j}^{k+1})=\sum_{i=1}^{s_1}\int_{\Omega} \frac{\xi_i}{2} |D_1 u_i^{k+1}|^2 \tmop{dx} +\sum_{i=s_1+1}^{s}\int_{\Omega} \frac{1}{2M_i} |\mathbf{j}_i^{k+1}|^2 \tmop{dx}.
$$

We then consider the approximation of $\partial_t{\mathcal{E}}$. Let $\tilde{\mathcal{E}}(\tmmathbf{u})$ be an approximation to $\mathcal{E}(\tmmathbf{u})$ on the time interval $(t_k, t_{k+1})$. Then we set
$$
\partial_t{\mathcal{E}}\approx D_{1}  \tilde{\mathcal{E}}(\tmmathbf{u}^k;\tmmathbf{u}^{k+1}) := \frac{ \tilde{\mathcal{E}}(\tmmathbf{u}^{k+1})- \tilde{\mathcal{E}}(\tmmathbf{u}^k)}{\tau} .
$$

%

The discrete Rayleigh functional is given by
\begin{equation}\label{e:disRayleigh}
 \mathcal{R}_{\tau}(\tmmathbf{u}^{k};\tmmathbf{u}^{k+1},\tmmathbf{j}^{k+1}) \assign D_{1} \tilde{\mathcal{E}}(\tmmathbf{u}^{k+1}) + \Phi_{\tau}(\tmmathbf{u}^{k};\tmmathbf{u}^{k+1},\tmmathbf{j}^{k+1}).
 \end{equation}

With the above definition, we compute $\tmmathbf{u}^{k+1}$ by minimizing the following semi-discrete Rayleigh functional:
\begin{equation}\label{e:Onsager1}
\begin{aligned}
(\tmmathbf{u}^{k+1}, \tmmathbf{j}^{k+1})=\ &\mathrm{argmin}_{\tmmathbf{u},\tmmathbf{j}} \mathcal{R}_{\tau}(\tmmathbf{u}^{k};\tmmathbf{u},\tmmathbf{j})\\
&\text{s.t.}\quad  D_1 u_{i} + \nabla \cdot  \mathbf{j}_i=0, \qquad i=s_1+1,\cdots,s.
\end{aligned}
\end{equation}
We denote by $J_{\tau}$ the set of minimizers of the problem~\eqref{e:Onsager1}.

 \subsection{Connection with classical numerical methods}
%
%
We show that the problem~\eqref{e:Onsager1} is closely related to some well-known numerical methods.

  (1).  {\it De Giorgi's minimizing movement scheme.}

We first use the original energy functional for $\tilde{\mathcal{E}}$, i.e.,
$$\tilde{\mathcal{E}}=\mathcal{E}_1:=\mathcal{E}.$$
Here we introduce a new notation $\mathcal{E}_1$ for the energy $\mathcal{E}$ to compare with other definitions below. In this case, the discrete Rayleighian is
\begin{equation}\label{e:disRayleigh1}
 \mathcal{R}_{\tau,1}(\tmmathbf{u}^{k};\tmmathbf{u}^{k+1},\tmmathbf{j}^{k+1} \assign D_{1} {\mathcal{E}}(\tmmathbf{u}^{k+1}) + \Phi_{\tau}(\tmmathbf{u}^{k};\tmmathbf{u}^{k+1},\tmmathbf{j}^{k+1}).
 \end{equation}
The scheme~\eqref{e:Onsager1} reduces to the standard De Giorgi minimizing movement scheme. For example, suppose there is only one nonconserved unknown function; then the scheme~\eqref{e:Onsager1} reduces to
\[
u^{k+1}= \mathrm{argmin}_u \mathcal{R}_{\tau,1}
= \mathrm{argmin}_u \left\{ \frac{1}{2} \int_{\Omega} \left( \frac{u -
   u^k}{\tau} \right)^2 \tmop{dx} + \frac{\mathcal{E} (u) - \mathcal{E}
   (u^k)}{\tau} \right\} .
\]
This is equivalent to
\[ u^{k+1}= \mathrm{argmin}_u \left\{ \int_{\Omega} \frac{(u - u^k)^2}{2
   \tau} \tmop{dx} + \mathcal{E} (u) \right\} . \]
This is the well-known De Giorgi minimizing movement scheme \cite{degiorgi1993new,ambrosio2005gradient,chen2025onsager}.

In general, when $\tau$ is sufficiently small that the Rayleigh functional $\mathcal{R}_{\tau}$ is convex, the optimization problem~\eqref{e:Onsager1} has a unique minimizer. In this case, we introduce Lagrange multipliers $\mu_i$ for the constraints in \eqref{e:Onsager1}. We introduce an augmented functional
$$
\tilde{\mathcal{R}}_{\tau,1}=\mathcal{R}_{\tau,1}-\sum_{i=s_1+1}^s \int_{\Omega}\mu_i (D_1 u_{i} + \nabla \cdot  \mathbf{j}_i)\tmop{dx}.
$$
Taking variations of $\tilde{\mathcal{R}}_{\tau,1}$ with respect to $u_i$, $\mathbf{j}_i$, and $\mu_i$, we are led to the following Euler--Lagrange equation:
\begin{equation}\label{e:ImEuler}
\begin{aligned}
\left\{
\begin{aligned}
& \xi_i \frac{u_i^{k+1}-u_i^k}{\tau}+\frac{\delta \mathcal{E}}{\delta u_i}(\tmmathbf{u}^{k+1})=0, \qquad  i=1,\cdots,s_1;\\
&  \frac{u_i^{k+1}-u_i^k}{\tau} + \nabla \cdot  \mathbf{j}_i^{k+1}=0,\quad \mathbf{j}_i^{k+1}=-M_i \nabla \frac{\delta \mathcal{E}}{\delta u_i}(\tmmathbf{u}^{k+1}),  \qquad i=s_1+1,\cdots,s.
\end{aligned}
\right.
\end{aligned}
\end{equation}
This yields the standard backward Euler scheme.

(2). {\it The forward Euler scheme.}

The backward Euler scheme is a fully implicit scheme.
To make the problem easier to solve, we may linearize ${\mathcal{E}}(\tmmathbf{u})$ on the time interval $(t_k,t_{k+1})$ as follows:
\begin{align}\label{e:E1}
\mathcal{E}_2(\tmmathbf{u})\assign \mathcal{E}(\tmmathbf{u}^k)+ \sum_{i=1}^{s} \langle \frac{\delta\mathcal{E}}{\delta u_i} (\tmmathbf{u}^k),  \tmmathbf{u}-\tmmathbf{u}^k\rangle.
\end{align}
We set $\tilde{\mathcal{E}}=\mathcal{E}_2$.
The discrete Rayleighian functional is
\begin{equation}\label{e:disRayleigh2}
   \mathcal{R}_{\tau,2}(\tmmathbf{u}^{k};\tmmathbf{u}^{k+1},\tmmathbf{j}^{k+1}) \assign    D_1 \mathcal{E}_2 (\tmmathbf{u}^k;\tmmathbf{u}^{k+1}) + \Phi_{\tau}(\tmmathbf{u}^{k};\tmmathbf{u}^{k+1},\tmmathbf{j}^{k+1}),
\end{equation}
where
\[   D_1 \mathcal{E}_2 (\tmmathbf{u}^k;\tmmathbf{u}^{k+1}) =
 \frac{\mathcal{E}_2(\tmmathbf{u}^{k+1})-\mathcal{E}_2(\tmmathbf{u}^k)}{\tau} =
   \sum_{i=1}^{s}\langle\frac{\delta \mathcal{E}}{\delta u_i} (\tmmathbf{u}^k), D_1 {u}_i ^{k+1}\rangle. \]

\rev{Note that} $D_{1}{\mathcal{E}}_2$ is linear with respect to $\tmmathbf{u}^{k+1}$.
In this case, the problem~\eqref{e:Onsager1} admits a unique minimizer, and the corresponding Euler--Lagrange equations are
\begin{equation}\label{e:ExEuler}
\begin{aligned}
\left\{
\begin{aligned}
&\xi_i \frac{u_i^{k+1}-u_i^k}{\tau}+\frac{\delta \mathcal{E}}{\delta u_i}(\tmmathbf{u}^{k})=0, \qquad  i=1,\cdots,s_1;\\
&  \frac{u_i^{k+1}-u_i^k}{\tau} + \nabla \cdot  \mathbf{j}_i^{k+1}=0,\quad \mathbf{j}_i^{k+1}=-M_i \nabla \frac{\delta \mathcal{E}}{\delta u_i}(\tmmathbf{u}^{k}),  \qquad i=s_1+1,\cdots,s.
\end{aligned}
\right.
\end{aligned}
\end{equation}
This is the forward Euler scheme.

(3). {\it The convex-splitting scheme and the stabilized scheme} 

Suppose that the energy $\mathcal{E}$ can be divided into a convex part and a concave part as follows:
\[ \mathcal{E}(\tmmathbf{u}) = \mathcal{E}_{cx}(\tmmathbf{u}) + \mathcal{E}_{cv}(\tmmathbf{u}).\]
Here $\mathcal{E}_{cx}$ is convex and $\mathcal{E}_{cv}$ is concave with respect to $\tmmathbf{u}$.
We linearize only the concave part $\mathcal{E}_{cv}$ on the time interval $(t_k,t_{k+1})$ and define
\begin{align}\label{e:E2}
\mathcal{E}_3(\tmmathbf{u})\assign \mathcal{E}_{cx}(\tmmathbf{u}) +  \mathcal{E}_{cv}(\tmmathbf{u}^k)+ \sum_{i=1}^{s} \langle \frac{\delta\mathcal{E}_{cv}}{\delta u_i} (\tmmathbf{u}^k),  \tmmathbf{u}-\tmmathbf{u}^k\rangle.
\end{align}
We set $\tilde{\mathcal{E}}= \mathcal{E}_3$ in \eqref{e:Onsager1}. Then the discrete Rayleighian functional is
\begin{equation}\label{e:disRayleigh3}
   \mathcal{R}_{\tau,3}(\tmmathbf{u}^{k};\tmmathbf{u}^{k+1},\tmmathbf{j}^{k+1}) \assign    D_{1} {\mathcal{E}_3} (\tmmathbf{u}^k; \tmmathbf{u}^{k + 1})  + \Phi_{\tau}(\tmmathbf{u}^{k};\tmmathbf{u}^{k+1},\tmmathbf{j}^{k+1}),
\end{equation}
where
\begin{align*}
D_{1} {\mathcal{E}_3} (\tmmathbf{u}^k; \tmmathbf{u}^{k + 1}) &= \frac{\mathcal{E}_3(\tmmathbf{u}^{k+1})-\mathcal{E}_3(\tmmathbf{u}^{k})}{\tau} \\
   &= \frac{\mathcal{E}_{cx} (\tmmathbf{u}^{k + 1}) -
   \mathcal{E}_{cx}  (\tmmathbf{u}^k)}{\tau} +\sum_{i=1}^{s} \langle \frac{\delta \mathcal{E}_{cv}}{\delta
   u_i} (\tmmathbf{u}^k), D_{1} u_i^{k+1} \rangle.
\end{align*}

\rev{Note that} the energy $\mathcal{E}_3$ is convex with respect to $\tmmathbf{u}^{k+1}$. In this case,
the convex optimization problem~\eqref{e:Onsager1} admits a unique minimizer. The minimizer satisfies the following Euler--Lagrange equation:
\begin{equation}\label{e:Split}
\begin{aligned}
\left\{
\begin{aligned}
&\xi_i \frac{u_i^{k+1}-u_i^k}{\tau}+\frac{\delta \mathcal{E}_{cx}}{\delta u_i}(\tmmathbf{u}^{k+1})+\frac{\delta \mathcal{E}_{cv}}{\delta u_i}(\tmmathbf{u}^{k})=0, \qquad  i=1,\cdots,s_1;\\
&  \frac{u_i^{k+1}-u_i^k}{\tau} + \nabla \cdot  \mathbf{j}_i^{k+1}=0,\quad\\ & \mathbf{j}_i^{k+1}=-M_i \nabla \Big(\frac{\delta \mathcal{E}_{cx}}{\delta u_i}(\tmmathbf{u}^{k+1})+\frac{\delta \mathcal{E}_{cv}}{\delta u_i}(\tmmathbf{u}^{k}) \Big), \qquad i=s_1+1,\cdots,s.
\end{aligned}
\right.
\end{aligned}
\end{equation}
This is the standard convex-splitting scheme\cite{eyre1998unconditionally}.

\rev{Note that} the convex splitting of an energy functional may not be unique. A stabilized scheme can be viewed as a special convex-splitting scheme. For example, consider an energy functional $\mathcal{E}(u)$ of a scalar unknown $u$. We suppose that $\mathcal{E}(u)+ \frac{S}{2}\int_{\Omega} u^2 \tmop{dx}$ is a convex functional. Then we may set $\mathcal{E}_{cx}(u)=\mathcal{E}(u)+ \frac{S}{2} \int_{\Omega} u^2 \tmop{dx}$ and $\mathcal{E}_{cv}(u)=-\frac{S}{2} \int_{\Omega} u^2 \tmop{dx}$. Then the convex-splitting scheme reduces to
\[ u^{k + 1} = u^k - \tau \left( \frac{\delta \mathcal{E}}{\delta u} (u^{k +
   1})  + S ( u^{k + 1} -u^{k} ) \right) . \]
This is a standard stabilized scheme\cite{shen2010numerical}.

(4). {\it The DVD scheme}

%
%
For a functional $\mathcal{E}$, the discrete variational derivative on the time interval $(t_k,t_{k+1})$ can be defined as \cite{celledoni2012preserving}
\begin{equation}
\frac{\delta \mathcal{E}}{\delta({u}_i^k,{u}_i^{k+1})}= \int_0^1\frac{\delta \mathcal{E}}{\delta {u}_i}((1-s)\tmmathbf{u}^k+s\tmmathbf{u}^{k+1}) \tmop{ds}.
\end{equation}

We introduce an approximation of $\mathcal{E}$ on $(t_k,t_{k+1})$ as follows:
$$
\mathcal{E}_4(\tmmathbf{u})=\int_{0}^1 s^{-1}\Big(\mathcal{E}((1-s)\tmmathbf{u}^k+s\tmmathbf{u})- \mathcal{E}(\tmmathbf{u}^k)\Big)\tmop{ds} + \mathcal{E}(\tmmathbf{u}^k).
$$
\rev{It follows that}
\begin{equation}\label{e:temp0}
\frac{\delta \mathcal{E}_4}{\delta {u}_i}(\tmmathbf{u}^{k+1})=\frac{\delta \mathcal{E}}{\delta({u}_i^k,{u}_i^{k+1})}, \qquad i=1,\cdots,s.
\end{equation}
We set $\tilde{\mathcal{E}}= \mathcal{E}_4$ in \eqref{e:Onsager1}. Then the discrete Rayleighian functional is
\begin{equation}\label{e:disRayleigh4}
   \mathcal{R}_{\tau,4}(\tmmathbf{u}^{k};\tmmathbf{u}^{k+1},\tmmathbf{j}^{k+1}) \assign    D_{1} {\mathcal{E}_4} (\tmmathbf{u}^k; \tmmathbf{u}^{k + 1})  + \Phi_{\tau}(\tmmathbf{u}^{k};\tmmathbf{u}^{k+1},\tmmathbf{j}^{k+1}),
\end{equation}
where
$$
D_{1}\mathcal{E}_4(\tmmathbf{u}^k;\tmmathbf{u}^{k+1})= 
\frac{1}{\tau}\int_{0}^1 s^{-1}\Big(\mathcal{E}((1-s)\tmmathbf{u}^k+s\tmmathbf{u}^{k+1})- \mathcal{E}(\tmmathbf{u}^k)\Big)\tmop{ds}.
$$

%
By the discrete Onsager principle, the solution at time $t_{k+1}$ is computed by~\eqref{e:Onsager1}.
Suppose that the Rayleigh functional is convex, so that the optimization problem admits a unique minimizer. The minimizer can be computed by solving the Euler--Lagrange equation
\begin{equation}\label{e:DVD}
\begin{aligned}
\left\{
\begin{aligned}
& \xi_i\ \frac{u_i^{k+1}-u_i^k}{\tau}+\frac{\delta \mathcal{E}}{\delta(u_i^k,u_i^{k+1})}=0, \qquad \qquad\qquad\qquad\qquad i=1,\cdots,s_1;\\
&  \frac{u_i^{k+1}-u_i^k}{\tau} + \nabla \cdot  \mathbf{j}_i^{k+1}=0,\quad \mathbf{j}_i^{k+1}=-M_i \nabla \Big(\frac{\delta \mathcal{E}}{\delta(u_i^k,u_i^{k+1})} \Big), \qquad i=s_1+1,\cdots,s.
\end{aligned}
\right.
\end{aligned}
\end{equation}
This is the DVD scheme used in the literature\cite{du1991numerical,furihata1999finite}.

(5). {\it The IEQ and SAV schemes}

\rev{The IEQ and SAV schemes are unconditionally stable with respect to a modified energy\cite{yang2016linear,shen2018scalar}. Both methods reformulate the energy as a quadratic functional by introducing an auxiliary function or scalar variable. We show how these methods can be derived from the variational problem~\eqref{e:Onsager1}. We present only the  derivation for the SAV scheme in detail; the  derivation for the IEQ scheme is analogous.}

Suppose that the energy functional is bounded below and can be written as
\[ \mathcal{E}(\tmmathbf{u}) = \mathcal{E}_q(\tmmathbf{u}) + \mathcal{E}_r(\tmmathbf{u}), \]
where $\mathcal{E}_q(\tmmathbf{u}) = \frac{1}{2}\sum_{i=1}^s \langle u_i, \mathcal{L}_i u_i\rangle$ and
$\mathcal{L}_i$ is a linear positive-definite operator. Without loss of generality, suppose that
$\mathcal{E}_r \geq 0$ (by adding a positive constant if necessary). We introduce a new variable $R(t)=\mathcal{E}_r^{1/2}$ so that
\begin{equation}\label{e:E3}
\mathcal{E}_5(\tmmathbf{u},R) = \mathcal{E}_q(\tmmathbf{u}) +  (R(t))^2.
\end{equation}
The time derivative of the energy is given by
\[
\partial_t{\mathcal{E}}_5=\sum_{i=1}^{s} \langle \mathcal{L}_i u_i,\partial_t{u}_i \rangle+ 2 R    \partial_t{R}
\]
with
\begin{equation}\label{e:temp1}
\partial_t{R}=\frac{1}{2}\mathcal{E}_r^{-\frac{1}{2}}\left(  \sum_{i=1}^{s} \langle  \frac{\delta \mathcal{E}_r}{\delta u_i} ,\partial_t{u}_i \rangle\right).
\end{equation}
The main advantage of the above reformulation is that the modified energy is a quadratic form and the time derivative of the auxiliary variable is a linear function of $\partial_t{R}$ and $\partial_t{\mathbf u}$. This will help to construct linear energy-stable schemes.

We approximate the time derivative of $\mathcal{E}(\tmmathbf{u})$ on the time interval $(t_k,t_{k+1})$ by
\[
D_{1} \mathcal{E}_5(\tmmathbf{u}^k,R^k; \tmmathbf{u},R)
= \frac{\mathcal{E}_q(\tmmathbf{u}) - \mathcal{E}_q(\tmmathbf{u}^k)}{\tau}
+ \frac{R^2 - (R^k)^2}{\tau}.
\]
We choose $\tilde{\mathcal{E}}=\mathcal{E}_5$ in \eqref{e:Onsager1}. Since we introduce a new variable, the problem~\eqref{e:Onsager1} should be modified accordingly.
We define a discrete Rayleigh functional by
$$
\mathcal{R}_{\tau,5}(\tmmathbf{u}^{k},R^k;\tmmathbf{u},\tmmathbf{j},R)
=\Phi_{\tau}(\tmmathbf{u}^{k};\tmmathbf{u},\tmmathbf{j})
+ D_{1} \mathcal{E}_5(\tmmathbf{u}^k,R^k; \tmmathbf{u},R).
$$
We further discretize the constraint \eqref{e:temp1} as follows:
$$
\frac{R-R^k}{\tau}
=\frac{1}{2}(\mathcal{E}_r(\tmmathbf{u}^k))^{-\frac{1}{2}}
\left(
\sum_{i=1}^{s}
\left\langle
\frac{\delta \mathcal{E}_r}{\delta u_i}(\tmmathbf{u}^k),
\frac{u_i-u_i^k}{\tau}
\right\rangle
\right).
$$

By the discrete Onsager principle,
$(\tmmathbf{u}^{k+1}, \tmmathbf{j}^{k+1}, R^{k+1})$
is obtained by minimizing the following discrete Rayleigh functional:
\begin{equation}\label{e:Onsager2}
\begin{aligned}
&\min_{\tmmathbf{u},\mathbf{j}_i,R}
\mathcal{R}_{\tau,5}(\tmmathbf{u}^{k},R^k;\tmmathbf{u},\tmmathbf{j},R)\\
&\text{s.t.}\quad
D_1 u_{i} + \nabla \cdot \mathbf{j}_i=0,
\qquad i=s_1+1,\cdots,s,\\
&\quad\quad
R -R^k
=\frac{1}{2}(\mathcal{E}_r(\tmmathbf{u}^k))^{-\frac{1}{2}}
\sum_{i=1}^{s}
\left\langle
\frac{\delta \mathcal{E}_r}{\delta u_i}(\tmmathbf{u}^k),
u_i -u_i^k
\right\rangle.
\end{aligned}
\end{equation}

%
The above problem is to minimize a quadratic functional with linear constraints. The minimizer is unique and satisfies the following Euler--Lagrange equation:
\begin{equation}\label{e:SAV}
\begin{aligned}
\left\{
\begin{aligned}
& \xi_i \frac{u_i^{k+1}-u_i^k}{\tau}+ \mathcal{L}_i u_i^{k + 1}
+ \mathcal{E}_r^{-\frac{1}{2}} (\tmmathbf{u}^k)
  \frac{\delta \mathcal{E}_r}{\delta u_i} (\tmmathbf{u}^k) R^{k + 1}=0,
  \qquad  i=1,\cdots,s_1;\\
&  \frac{u_i^{k+1}-u_i^k}{\tau} + \nabla \cdot  \mathbf{j}_i^{k+1}=0,
  \qquad\qquad\qquad\qquad\qquad\quad i=s_1+1,\cdots,s;\\
& \mathbf{j}_i^{k+1}
= -M_i \nabla ( \mathcal{L}_i u_i^{k + 1})
  - M_i R^{k + 1}\nabla \Big(
  \mathcal{E}_r^{-\frac{1}{2}} (\tmmathbf{u}^k)
  \frac{\delta \mathcal{E}_r}{\delta u_i} (\tmmathbf{u}^k)
  \Big), \qquad i=s_1+1,\cdots,s.
\end{aligned}
\right.
\end{aligned}
\end{equation}

Suppose $\mathcal{E}_r=\int_{\Omega} f(\tmmathbf{u})\tmop{dx}$ and $f$ is a positive function. We introduce an auxiliary function $q(x,t)=(f(\tmmathbf{u}))^{\frac12}$. We denote
$$
\mathcal{E}_6(\tmmathbf{u},q)= \mathcal{E}_q(\tmmathbf{u}) + \int_{\Omega} q^2(x,t) \tmop{dx}.
$$
A similar derivation to the one above also leads to the standard IEQ scheme \cite{yang2016linear,zhao2017numerical}.

\subsection{\rev{Energy stability}}
%

From the above discussion, we see that all the above schemes can be derived from the discrete Onsager principle. We summarize the choices of the energy functionals in Table~\ref{tab:EngyDiss}.

\begin{table}[h!]
\centering
 \caption{Choice of the energy functional}
\begin{tabular}{l l }
\toprule
Schemes & Energy functional \\
\midrule
BEuler &  $\mathcal{E}_1=\mathcal{E}(\tmmathbf{u})$  \\
FEuler &  $\mathcal{E}_2= \mathcal{E}(\tmmathbf{u}^k)+ \sum_{i=1}^{s} \langle \frac{\delta\mathcal{E}}{\delta u_i} (\tmmathbf{u}^k),  \tmmathbf{u}-\tmmathbf{u}^k\rangle $  \\
CS &  $\mathcal{E}_3= \mathcal{E}_{cx}(\tmmathbf{u}) +  \mathcal{E}_{cv}(\tmmathbf{u}^k)+ \sum_{i=1}^{s} \langle \frac{\delta\mathcal{E}_{cv}}{\delta u_i} (\tmmathbf{u}^k),  \tmmathbf{u}-\tmmathbf{u}^k\rangle $  \\
DVD &  $\mathcal{E}_4=\int_{0}^1 s^{-1}\Big(\mathcal{E}((1-s)\tmmathbf{u}^k+s\tmmathbf{u})- \mathcal{E}(\tmmathbf{u}^k)\Big)\tmop{ds} + \mathcal{E}(\tmmathbf{u}^k)$   \\
SAV &  $\mathcal{E}_5=\mathcal{E}_q(\tmmathbf{u}) +  (R(t))^2 $    \\
IEQ &  $\mathcal{E}_6=\mathcal{E}_q(\tmmathbf{u})+\int_{\Omega} q^2(x,t) \tmop{dx}$  \\
\bottomrule
\end{tabular}
\label{tab:EngyDiss}
\end{table}

In this subsection, we present a unified analysis of the energy stability of the numerical solutions of the above schemes.
Most of the results are known and have been proved separately in the literature for various systems.

%
\begin{mytheorem}\label{th:main}
Suppose that the set $J_{\tau}$ of minimizers for \eqref{e:Onsager1} is not empty. \rev{Given $\tmmathbf{u}^k$, let}
$(\tmmathbf{u}^{k+1},\tmmathbf{j}^{k+1})\in J_{\tau}$ be a minimizer. Then we have
\begin{align}
&\tilde{\mathcal{E}}(\tmmathbf{u}^{k+1})-\tilde{\mathcal{E}}(\tmmathbf{u}^{k})\leq -\tau\Phi_\tau(\tmmathbf{u}^{k};\tmmathbf{u}^{k+1},\tmmathbf{j}^{k+1})\leq 0, \label{e:discreteEnergyDecay}\\
&\int_{\Omega}{u}_i^{k+1} \tmop{dx}=\int_{\Omega}{u}_i^{k} \tmop{dx}.
\end{align}
Similarly, the conclusion holds for the solutions of the problem~\eqref{e:Onsager2}.
\end{mytheorem}
\begin{proof}
We prove the results only for the problem~\eqref{e:Onsager1}. The result for \eqref{e:Onsager2} can be proved similarly.
From the optimization problem~\eqref{e:Onsager1}, we have
\begin{equation*}
\mathcal{R}_{\tau}(\tmmathbf{u}^{k};\tmmathbf{u}^{k+1}, \mathbf{j}^{k+1})\leq
\mathcal{R}_{\tau}(\tmmathbf{u}^{k};\tmmathbf{u}^{k}, \tmmathbf{0})=0.
\end{equation*}
\rev{Note that}
$$
\mathcal{R}_{\tau}(\tmmathbf{u}^{k};\tmmathbf{u}^{k+1}, \tmmathbf{j}^{k+1})
=\frac{\tilde{\mathcal{E}}(\tmmathbf{u}^{k+1})-\tilde{\mathcal{E}}(\tmmathbf{u}^k)}{\tau}+\Phi_{\tau}(\tmmathbf{u}^{k};\tmmathbf{u}^{k+1}, \tmmathbf{j}^{k+1}).
$$
This immediately leads to~\eqref{e:discreteEnergyDecay}.

The mass conservation property \rev{follows} from the constraint in \eqref{e:Onsager1}, noting that
$D_1 u_i={(u^{k+1}_i-u^{k}_i)}/{\tau}$.
\end{proof}

\rev{The preceding theorem motivates the following definition of energy dissipation.}
\begin{mydefinition}
Given $\tmmathbf{u}^k$, let $\tmmathbf{u}^{k+1}$ be the solution of a numerical scheme.
We say that the scheme is {\rm dissipative with respect to $\tilde{\mathcal{E}}$ and $\Phi_{\tau}$} if
\begin{equation}\label{e:DisspDVD}
\tilde{\mathcal{E}}(\tmmathbf{u}^{k+1})-\tilde{\mathcal{E}}(\tmmathbf{u}^{k})\leq -\tau\Phi_\tau(\tmmathbf{u}^{k};\tmmathbf{u}^{k+1},\tmmathbf{j}^{k+1})\leq 0.
\end{equation}
We say that the scheme is exactly dissipative with respect to $\tilde{\mathcal{E}}$ and $\Phi_{\tau}$ if the above inequality holds as an equality.
\end{mydefinition}

From this theorem and the definitions of $\tilde{\mathcal{E}}$ in the different cases, we obtain the following results, which state the energy dissipation relations for these schemes.
\begin{mycorollary}\label{coro:3.1}   
For the schemes in Section 3.2, we have the following results:
\begin{enumerate}[label=(\roman*)]
\item If the energy functional $\mathcal{E}$ is convex, the backward Euler scheme~\eqref{e:ImEuler} is dissipative with respect to $\mathcal{E}$ and $\Phi_{\tau}$ for all $\tau>0$.
\item If the energy functional $\mathcal{E}$ is concave, the forward Euler scheme~\eqref{e:ExEuler} is dissipative with respect to $\mathcal{E}$ and $\Phi_{\tau}$ for all $\tau>0$.
\item If the energy functional $\mathcal{E}$ can be divided into a concave part and a convex part, the convex-splitting scheme~\eqref{e:Split} is dissipative with respect to $\mathcal{E}$ and $\Phi_{\tau}$ for all $\tau>0$.
\item If $\mathcal{R}_{\tau,4}$ is convex, the DVD scheme \eqref{e:DVD} is exactly dissipative with respect to $\mathcal{E}$ and $\Phi_{\tau}$ for all $\tau>0$.
\item The SAV scheme \eqref{e:SAV} is dissipative with respect to the modified energy $\mathcal{E}_5$ and $\Phi_{\tau}$ for all $\tau>0$.
\end{enumerate}
\end{mycorollary}

\begin{proof}
(i). When the energy functional $\mathcal{E}_1=\mathcal{E}$ is convex, the discrete Rayleigh functional
$\mathcal{R}_{\tau,1}(\tmmathbf{u}^k;\tmmathbf{u},\tmmathbf{j})$ is convex with respect to $\tmmathbf{u}$ and $\mathbf{j}_i$, $i=s_1+1,\cdots,s$. The energy-minimization problem~\eqref{e:Onsager1} has a unique minimizer satisfying equation~\eqref{e:ImEuler}. By Eq.~\eqref{e:discreteEnergyDecay} in Theorem~\ref{th:main}, we see that the implicit scheme~\eqref{e:ImEuler} is unconditionally dissipative with respect to the original energy $\mathcal{E}$.

(ii). Since $\mathcal{E}_2(\tmmathbf{u}^k;\tmmathbf{u})$ is a linear functional of $\tmmathbf{u}$, the discrete Rayleigh functional
$\mathcal{R}_{\tau,2}(\tmmathbf{u}^k;\tmmathbf{u},\tmmathbf{j})$ is convex with respect to $\tmmathbf{u}$ and $\mathbf{j}_i$, $i=s_1+1,\cdots,s$. By Eq.~\eqref{e:discreteEnergyDecay} again, we have
$$
\mathcal{E}_2(\tmmathbf{u}^{k+1})-\mathcal{E}_2(\tmmathbf{u}^{k})\leq -\tau\Phi_\tau(\tmmathbf{u}^{k};\tmmathbf{u}^{k+1},\tmmathbf{j}^{k+1})\leq 0.
$$
By the definition of $\mathcal{E}_2$, when $\mathcal{E}$ is concave, we have
\[
\mathcal{E}_2(\tmmathbf{u}^{k+1})-\mathcal{E}_2(\tmmathbf{u}^{k})
= \sum_{i=1}^{s} \left\langle \frac{\delta\mathcal{E}}{\delta u_i} (\tmmathbf{u}^k),  u_i^{k+1}-u_i^k\right\rangle
\geq \mathcal{E}(\tmmathbf{u}^{k+1})-\mathcal{E}(\tmmathbf{u}^{k}).
\]
\rev{Combining the two inequalities shows that} the explicit scheme~\eqref{e:ExEuler} is unconditionally dissipative with respect to the original energy $\mathcal{E}$ in this case.

The proof of (iii) is similar to that of (ii). For (v), notice that the modified energy $\mathcal{E}_5$ is a quadratic form in $\tmmathbf{u}$ and $R(t)$, so it is a convex functional. The proof of (v) is similar to that of (i). In the following, we prove the energy dissipation relation for the DVD scheme in (iv).

(iv). We multiply the first equation in \eqref{e:DVD} by $\frac{u_i^{k+1}-u_i^{k}}{\tau}$ and integrate over $\Omega$:
\begin{equation*}
\int_{\Omega}\xi_i\frac{(u_i^{k+1}-u_i^{k})^2}{\tau^2} \tmop{dx}
+ \left\langle\frac{\delta \mathcal{E}}{\delta({u}_i^k,{u}_i^{k+1})}, \frac{u_i^{k+1}-u_i^{k}}{\tau}\right\rangle=0, \qquad i=1,\cdots,s_1.
\end{equation*}
We multiply the second equation in \eqref{e:DVD} by $\frac{\delta \mathcal{E}}{\delta({u}_i^k,{u}_i^{k+1})}$ and integrate over $\Omega$. A direct calculation gives
\begin{align*}
\left\langle\frac{\delta \mathcal{E}}{\delta({u}_i^k,{u}_i^{k+1})}, \frac{u_i^{k+1}-u_i^{k}}{\tau} \right\rangle
& = -\int_{\Omega}\nabla\cdot\mathbf{j}_i \frac{\delta \mathcal{E}}{\delta({u}_i^k,{u}_i^{k+1})} \tmop{dx}
=\int_{\Omega}\mathbf{j}_i \cdot\nabla \frac{\delta \mathcal{E}}{\delta({u}_i^k,{u}_i^{k+1})} \tmop{dx}
\\
&=- \int_{\Omega}\frac{|\mathbf{j}_i|^2}{M_i} \tmop{dx}.
\end{align*}
Here we have used the no-flux boundary condition that $\mathbf{j}_i\cdot\mathbf{n}=0$ on $\partial\Omega$.
\rev{Direct calculation shows that} the discrete variational derivative satisfies the following equality:
\begin{align}
\sum_{i=1}^s \left\langle \frac{\delta \mathcal{E}}{\delta({u}_i^k,{u}_i^{k+1})}, {u}_i^{k+1}-{u}_i^k\right\rangle
&= \int_0^1\sum_{i=1}^s  \left\langle  \frac{\delta \mathcal{E}}{\delta {u}_i }((1-s)\tmmathbf{u}^k+s\tmmathbf{u}^{k+1}),{u}_i^{k+1}-{u}_i^k \right\rangle \tmop{ds}\nonumber \\
&=  \int_0^1 \frac{d}{d s} \mathcal{E}((1-s)\tmmathbf{u}^k+s\tmmathbf{u}^{k+1})\tmop{ds}
= \mathcal{E}(\tmmathbf{u}^{k+1})-\mathcal{E}(\tmmathbf{u}^{k}).\label{e:DVDproperty}
\end{align}

Combining the two inequalities and using equality~\eqref{e:DVDproperty}, we obtain the equality in~\eqref{e:DisspDVD}.
\end{proof}

\rev{The preceding section focuses primarily on first-order schemes.} All these schemes are based on the same discretization of the dissipation functional, but with different approximations of the energy functional.
In the following, we show that the Onsager principle can also be used to derive higher-order energy-stable numerical schemes.

\section{\rev{BDF-type numerical schemes}}
%

We consider BDF-type numerical schemes in this section. Let $\tilde{\mathcal{E}}$ be an approximation of the energy functional $\mathcal{E}$, as in the previous section.

The generalization of the first-order scheme \eqref{e:Onsager1} to a BDF-type scheme is quite natural by using a higher-order approximation instead of the first-order finite difference. For simplicity of presentation, we consider only the BDF2 scheme in the derivations. Suppose that $\tmmathbf{u}^{k-1}$ and $\tmmathbf{u}^k$ are given. 
We set
\begin{align*}
&D_2 \tmmathbf{u}^{k+1}=\frac{3 \tmmathbf{u}^{k+1} - 4\tmmathbf{u}^k +\tmmathbf{u}^{k-1}}{2 \tau},   \\
     &D_{2} \tilde{\mathcal{E}}(\tmmathbf{u}^{k-1},\tmmathbf{u}^{k};
\tmmathbf{u}^{k+1}) := \frac{3 \tilde{\mathcal{E}}(\tmmathbf{u}^{k+1}) - 4
       \tilde{\mathcal{E}}(\tmmathbf{u}^k) + \tilde{\mathcal{E}} (\tmmathbf{u}^{k-1})}{2 \tau}.
\end{align*}
The conservation equation can be approximated by
\begin{equation}
D_2 u_i^{k+1} +\nabla\cdot \mathbf{j}_i^{k+1}=0, \qquad i=s_1+1,\cdots,s.
\end{equation}

We define the discrete dissipation functional as
\[
\widehat{\Phi}_{\tau}(\tmmathbf{u}^{k+1},\tmmathbf{j}^{k+1})
\assign \sum_{i=1}^{s_1}\int_{\Omega} \frac{\xi_i}{2} |D_2 u_i^{k+1}|^2 \tmop{dx}
+\!\!\sum_{i=s_1+1}^{s}\int_{\Omega} \frac{1}{2M_i} |\mathbf{j}_i^{k+1} |^2 \tmop{dx}.
\]
The discrete Rayleigh functional is given by
\[
\widehat{\mathcal{R}}_{\tau} (\tmmathbf{u}^{k-1},\tmmathbf{u}^{k};\tmmathbf{u}^{k+1},\tmmathbf{j}^{k+1})
\assign D_{2} \tilde{\mathcal{E}}(\tmmathbf{u}^{k-1},\tmmathbf{u}^{k};\tmmathbf{u}^{k+1})
+ \widehat{\Phi}_{\tau}(\tmmathbf{u}^{k+1},\tmmathbf{j}^{k+1}).
\]

With the above definition, we suppose that
$(\tmmathbf{u}^{k+1}, \tmmathbf{j}^{k+1})$
is obtained by minimizing the following semi-discrete Rayleigh functional:
\begin{equation}\label{e:Onsager3}
\begin{aligned}
(\tmmathbf{u}^{k+1}, \tmmathbf{j}^{k+1})
=\ &\mathrm{argmin}_{\tmmathbf{u},\tmmathbf{j}}
\widehat{\mathcal{R}}_{\tau}(\tmmathbf{u}^{k-1},\tmmathbf{u}^{k};\tmmathbf{u},\tmmathbf{j})\\
&\text{s.t.}\quad  D_2 u_{i} + \nabla \cdot  \mathbf{j}_i=0, \qquad i=s_1+1,\cdots,s.
\end{aligned}
\end{equation}
We denote by $J_{\tau}$ the set of minimizers of this optimization problem.

Similarly, when the functional $\widehat{\mathcal{R}}_{\tau}$ is convex, the minimizer is unique and satisfies the following Euler--Lagrange equation:
\begin{equation}\label{e:BDF2}
\begin{aligned}
\left\{
\begin{aligned}
& \xi_i \frac{3u_i^{k+1}-4u_i^k+u_i^{k-1}}{2\tau}+\frac{\delta\tilde{\mathcal{E}}}{\delta u_i}(\tmmathbf{u}^{k+1})=0, \qquad  i=1,\cdots,s_1;\\
&  \frac{3u_i^{k+1}-4u_i^k+u_i^{k-1}}{2\tau}+ \nabla \cdot  \mathbf{j}_i^{k+1}=0,\quad \\
&\mathbf{j}_i^{k+1}=-M_i\nabla \frac{\delta \tilde{\mathcal{E}} }{\delta u_i}(\tmmathbf{u}^{k+1}),  \qquad \qquad\qquad \qquad i=s_1+1,\cdots,s.
\end{aligned}
\right.
\end{aligned}
\end{equation}
This is the standard BDF2 scheme.


We denote by
$$
\widehat{\mathcal{E}}(\tmmathbf{u}^{k};\tmmathbf{u}^{k+1},\tilde{\tmmathbf{j}}^{k+1})
=\tilde{\mathcal{E}}(\tmmathbf{u}^{k+1})
+\sum_{i=1}^{s_1}\int_{\Omega}\frac{|u_i^{k+1}-u_i^k|^2}{4\tau} \tmop{dx}
+\sum_{i=s_1+1}^{s}\tau \int_{\Omega}\frac{|\tilde{\mathbf{j}}_i^{k+1}|^2}{4} \tmop{dx}
$$
the modified energy functional, and by
\[
\widehat{\Phi}_{\tau}(\tmmathbf{u}^{k};\tmmathbf{u}^{k+1},\tilde{\tmmathbf{j}}^{k+1})
= \sum_{i=1}^{s_1}\frac{1}{2}\int_{\Omega}\left(\frac{u_{i}^{k+1}-u_i^{k}}{\tau}\right)^2 \tmop{dx}
+  \sum_{i=s_1+1}^{s}\int_{\Omega}\frac{1}{2M_i}|\tilde{\mathbf{j}}_i^{k+1}|^2 \tmop{dx}
\]
the modified dissipation functional, where
$\tilde{\mathbf{j}}^{k+1}_{i}=-\nabla\big(\Delta^{-1}\frac{u_{i}^{k+1}-u_i^{k}}{\tau} \big)$.
\rev{Note that} the difference between $\widehat{\mathcal{E}}$ and $\mathcal{E}$ is of order $O(\tau)$.
$\widehat{\Phi}_{\tau}$ is similar to that for the first-order schemes in the previous section.
Hereinafter, we define the operator $\mathcal{A}= -\nabla(\Delta^{-1})$.


\begin{theorem}
Suppose that $J_{\tau}$ is nonempty for the problem~\eqref{e:Onsager3}. Then for any minimizer
$(\tmmathbf{u}^{k+1},\tilde{\tmmathbf{j}}^{k+1})\in J_{\tau}$,
$k>2$, we have
\begin{align}
\widehat{\mathcal{E}} (\tmmathbf{u}^{k};\tmmathbf{u}^{k + 1},\tilde{\tmmathbf{j}}^{k+1})
&-\widehat{\mathcal{E}} (\tmmathbf{u}^{k-1};\tmmathbf{u}^{k},\tilde{\tmmathbf{j}}^{k})\nonumber\\
&\leq  -\frac{\tau}{2} \widehat{\Phi}_{\tau}(\tmmathbf{u}^{k};\tmmathbf{u}^{k+1},\tilde{\tmmathbf{j}}^{k+1})\leq 0. \label{e:energydecayBDF2}
\end{align}
Suppose that $\int_{\Omega} u_i^1 \tmop{dx}=\int_{\Omega} u_i^0 \tmop{dx}$, $i=s_1+1,\cdots,s$. Then we have
$$
 \int_{\Omega} u_i^{k+1} \tmop{dx}=\int_{\Omega} u_i^{k} \tmop{dx}=\int_{\Omega} u_i^0 \tmop{dx},\qquad i=s_1+1,\cdots,s.
$$
\end{theorem}

\begin{proof}
From the optimization problem~\eqref{e:Onsager3}, we have
\begin{align*}
&\widehat{\mathcal{R}}_{\tau}(\tmmathbf{u}^{k};\tmmathbf{u}^{k+1},\tmmathbf{j}^{k+1})\leq 
\widehat{\mathcal{R}}_{\tau}(\tmmathbf{u}^{k};\tmmathbf{u}^{k},-\frac{1}{2}\tilde{\tmmathbf{j}}^{k-1})\\
&=\frac{-\tilde{\mathcal{E}}(\tmmathbf{u}^k)+\tilde{\mathcal{E}}(\tmmathbf{u}^{k-1})}{2\tau}
+\sum_{i=1}^{s_1}\int_{\Omega}\frac{\xi_i}{2}\left(\frac{u_i^{k}-u_i^{k-1}}{2\tau}\right)^2 \tmop{dx}
+\sum_{i=s_1+1}^s\int_{\Omega}\frac{1}{2M_i}\left|\frac{\tilde{\mathbf{j}}_i^k}{2}\right|^2 \tmop{dx}.
\end{align*}
This leads to
\begin{align*}
\frac{3(\tilde{\mathcal{E}}(\tmmathbf{u}^{k+1})-\tilde{\mathcal{E}}(\tmmathbf{u}^{k}))}{2\tau}
&+\sum_{i=1}^{s_1}\int_{\Omega}\frac{\xi_i}{2}\left(\frac{3(u_i^{k+1}-u_i^{k})}{2\tau}-\frac{u_i^{k}-u_i^{k-1}}{2\tau}\right)^2 \tmop{dx}\\
+\sum_{i=s_1+1}^s\int_{\Omega}\frac{1}{2M_i}|{\mathbf{j}_i^{k+1}}|^2 \tmop{dx}
&\ \leq\ \sum_{i=1}^{s_1}\int_{\Omega}\frac{\xi_i}{2}\left(\frac{u_i^{k}-u_i^{k-1}}{2\tau}\right)^2 \tmop{dx}
+\sum_{i=s_1+1}^s\int_{\Omega}\frac{1}{2M_i}\left|\frac{\tilde{\mathbf{j}}_i^k}{2}\right|^2 \tmop{dx}.
\end{align*}
Using the basic inequality
$
(3a-b)^2\geq 6a^2- 2b^2
$
and ${\mathbf{j}_i^{k+1}}=\frac{3}{2} \tilde{\mathbf{j}}_i^{k+1}-\frac{1}{2}\tilde{\mathbf{j}}_i^{k}$,
we derive
\begin{align*}
\tilde{\mathcal{E}}(\tmmathbf{u}^{k+1})-\tilde{\mathcal{E}}(\tmmathbf{u}^{k})
&+2 \sum_{i=1}^{s_1}\int_{\Omega}\frac{\xi_i}{2}\frac{(u_i^{k+1}-u_i^{k})^2}{2\tau} \tmop{dx}
+2\tau \sum_{i=s_1+1}^s\int_{\Omega}\frac{1}{2M_i}\left|\frac{\tilde{\mathbf{j}}_i^{k+1}}{2}\right|^2 \tmop{dx}\\
&\leq \sum_{i=1}^{s_1}\int_{\Omega}\frac{\xi_i}{2}\frac{(u_i^{k}-u_i^{k-1})^2}{2\tau} \tmop{dx}
+\tau \sum_{i=s_1+1}^s\int_{\Omega}\frac{1}{2M_i}\left|\frac{\tilde{\mathbf{j}}_i^k}{2}\right|^2 \tmop{dx}.
\end{align*}
This leads to \eqref{e:energydecayBDF2}.

The mass conservation property for $u_i$, $i=s_1+1,\cdots,s$, \rev{follows}:
\[
\int_{\Omega} u_i^{k+1} \tmop{dx}-\int_{\Omega} u_i^{k} \tmop{dx} =\frac{1}{3}\left(\int_{\Omega} u_i^{k} \tmop{dx}-\int_{\Omega} u_i^{k-1} \tmop{dx} \right).
\]
Since $\int_{\Omega} u_i^{1} \tmop{dx}=\int_{\Omega} u_i^{0} \tmop{dx}$ in the first time step, it follows from the above equation that $\int_{\Omega} u_i^{k+1} \tmop{dx}=\int_{\Omega} u_i^{k} \tmop{dx}$ for all $k>1$.
\end{proof}

\begin{remark}
We do not specify $\tilde{\mathcal{E}}$ in this section. Nevertheless, $\tilde{\mathcal{E}}$
can be chosen as in Table~\ref{tab:EngyDiss}. This leads to the various numerical schemes discussed in the previous section. The stability results in Corollary~\ref{coro:3.1} can be adapted to BDF-type schemes.
\end{remark}
  
\section{\rev{Runge--Kutta-type schemes}}
In this section, we consider Runge--Kutta-type schemes.
Energy-stable RK methods have been studied extensively in recent years \cite{shin2020energy,zaitzeff2021high,gong2020arbitrarily,zhang2024second,wang2025unified,huang2025high}. We provide a unified derivation of these methods. For simplicity, we consider a class of diagonally implicit RK schemes.
\rev{In these methods, the stage problems are solved sequentially.}
We describe the scheme in more detail for an $r$-stage scheme below.

\subsection{Derivation of the scheme}
\revred{Let $\alpha_i>0$ for $i=1,\ldots,r$. These diagonal RK coefficients need not be distinct or ordered.} Given $\tmmathbf{u}^k$ at time $t_k$, we compute $\tmmathbf{u}^{k+1}$ in several stages. Set $\tmmathbf{u}^{(0)}=\tmmathbf{u}^k$. We assume that $\tilde{\mathcal{E}}$ is an approximation of the energy $\mathcal{E}$.

%

{\it Stage 1. Compute $\tmmathbf{u}^{(1)}$ by the discrete Onsager principle as follows.}

Define
$$D_{\alpha_1\tau} {u}_i^{(1)}=\frac{{u}_i^{(1)}-{u}_i^{(0)}}{\alpha_1\tau },\quad
D_{\alpha_1\tau}\tilde{\mathcal{E}}(\tmmathbf{u}^{(0)};\tmmathbf{u}^{(1)})
=\frac{\tilde{\mathcal{E}}(\tmmathbf{u}^{(1)})-\tilde{\mathcal{E}}(\tmmathbf{u}^{(0)})}{\alpha_1\tau }.$$
We discretize the conservation equation by
\[
D_{\alpha_1\tau} u_i^{(1)}+\nabla\cdot \mathbf{j}_i^{(1)}=0, \qquad i=s_1+1,\cdots, s.
\]
Let
$$
\Phi^{(1)}_{\alpha_1 \tau}(\tmmathbf{u}^{(1)},\tmmathbf{j}^{(1)})
:=\sum_{i=1}^{s_1}\int_{\Omega} \frac{\xi_i}{2} |D_{\alpha_1\tau} u_i^{(1)}|^2 \tmop{dx}
+\!\!\sum_{i=s_1+1}^{s}\int_{\Omega} \frac{1}{2M_i} |\mathbf{j}_i^{(1)} |^2 \tmop{dx}.
$$
Then the solution $\tmmathbf{u}^{(1)}$ at the first stage is computed by
\begin{equation}\label{e:RK1}
\begin{aligned}
(\tmmathbf{u}^{(1)}, \tmmathbf{j}^{(1)})
=\ &\mathrm{argmin}_{\tmmathbf{u},\tmmathbf{j}}
{\mathcal{R}}_{\alpha_1\tau}^{(1)}
:=\Phi^{(1)}_{\alpha_1 \tau}(\tmmathbf{u},\tmmathbf{j})
+D_{\alpha_1\tau}\tilde{\mathcal{E}}(\tmmathbf{u}^{(0)};\tmmathbf{u}) \\
&\text{s.t.}\quad  D_{\alpha_1\tau} u_{i} + \nabla \cdot  \mathbf{j}_i=0, \qquad i=s_1+1,\cdots,s.
\end{aligned}
\end{equation}

%
 {\it Stage 2. Compute $\tmmathbf{u}^{(2)}$ by the discrete Onsager principle as follows.}
 
 Let $\beta_{20}$ and $\beta_{21}$ be two constants satisfying $\beta_{20}+\beta_{21}=1$.
 Define
 \begin{align*}
 &D_{\alpha_2\tau} {u}_i^{(2)}
 =\frac{{u}_i^{(2)}-(\beta_{21}{u}_i^{(1)}+\beta_{20}{u}_i^{(0)})}{\alpha_2\tau },\\
& D_{\alpha_2\tau}\tilde{\mathcal{E}}(\tmmathbf{u}^{(0)},\tmmathbf{u}^{(1)};\tmmathbf{u}^{(2)})
 =\frac{\tilde{\mathcal{E}}(\tmmathbf{u}^{(2)})
 -\big(\beta_{21}\tilde{\mathcal{E}}(\tmmathbf{u}^{(1)})
 +\beta_{20}\tilde{\mathcal{E}}(\tmmathbf{u}^{(0)})\big)}{\alpha_2\tau }.
 \end{align*}
 We discretize the conservation equation by
 \[
 D_{\alpha_2\tau} {u}_i^{(2)}+\nabla\cdot \mathbf{j}_i^{(2)}=0,
 \qquad i=s_1+1,\cdots, s.
 \]
 Let
 $$
 \Phi_{\alpha_2 \tau}^{(2)}(\tmmathbf{u}^{(2)},\tmmathbf{j}^{(2)} )
 :=\sum_{i=1}^{s_1}\int_{\Omega} \frac{\xi_i}{2} |D_{\alpha_2\tau} u_i^{(2)}|^2 \tmop{dx}
 +\!\!\sum_{i=s_1+1}^{s}\int_{\Omega} \frac{1}{2M_i} |\mathbf{j}_i^{(2)} |^2 \tmop{dx}.
 $$
 Then the solution
 $(\tmmathbf{u}^{(2)}, \tmmathbf{j}^{(2)})$
 at the second stage is computed by
 \begin{equation}\label{e:RK2}
 \begin{aligned}
 (\tmmathbf{u}^{(2)}, \tmmathbf{j}^{(2)})
 =\ &\mathrm{argmin}_{\tmmathbf{u},\tmmathbf{j}}
 \widehat{\mathcal{R}}^{(2)}_{\alpha_2\tau}
 :=\Phi^{(2)}_{\alpha_2 \tau}(\tmmathbf{u},\tmmathbf{j})
 +D_{\alpha_2\tau}\tilde{\mathcal{E}}(\tmmathbf{u}^{(0)},\tmmathbf{u}^{(1)};\tmmathbf{u}) \\
 &\text{s.t.}\quad  D_{\alpha_2\tau} u_{i} + \nabla \cdot  \mathbf{j}_i=0,
 \qquad i=s_1+1,\cdots,s.
 \end{aligned}
 \end{equation}

%
%

We continue this process through the $r$-th stage.

{\it Stage $r$. Compute $\tmmathbf{u}^{(r)}$ by the discrete Onsager principle.}

Let $\beta_{r0},\cdots,\beta_{r,r-1}$ be constants satisfying $\sum_{j=0}^{r-1}\beta_{rj}=1$. Define
 \begin{align*}
 &D_{\alpha_r\tau} {u}_i^{(r)}
=\frac{{u}_i^{(r)}-\sum_{j=0}^{r-1}\beta_{rj}{u}_i^{(j)}}{\alpha_r\tau },
\\
&D_{\alpha_r\tau}\tilde{\mathcal{E}}(\tmmathbf{u}^{(0)},\cdots,\tmmathbf{u}^{(r-1)};\tmmathbf{u}^{(r)})
=\frac{\tilde{\mathcal{E}}(\tmmathbf{u}^{(r)})
-\sum_{j=0}^{r-1}\beta_{rj}\tilde{\mathcal{E}}(\tmmathbf{u}^{(j)})}{\alpha_r\tau }.
 \end{align*}
We discretize the constraints as
\[
D_{\alpha_r\tau} {u}_i^{(r)}+\nabla\cdot \mathbf{j}_i^{(r)}=0,
\qquad i=s_1+1,\cdots, s.
\]
Let
$$
\Phi^{(r)}_{\alpha_r \tau}(\tmmathbf{u}^{(r)},\tmmathbf{j}^{(r)} )
:=\sum_{i=1}^{s_1}\int_{\Omega} \frac{\xi_i}{2} |D_{\alpha_r\tau} u_i^{(r)}|^2 \tmop{dx}
+\!\!\sum_{i=s_1+1}^{s}\int_{\Omega} \frac{1}{2M_i} |\mathbf{j}_i^{(r)} |^2 \tmop{dx}.
$$
Then the solution $\tmmathbf{u}^{(r)}$ at the $r$-th stage is computed by
\begin{equation}\label{e:RKr}
\begin{aligned}
(\tmmathbf{u}^{(r)}, \tmmathbf{j}_{s_1+1}^{(r)})
=\ &\mathrm{argmin}_{\tmmathbf{u},\tmmathbf{j}}
\widehat{\mathcal{R}}^{(r)}_{\alpha_r\tau}
:=\Phi^{(r)}_{\alpha_r \tau}(\tmmathbf{u},\tmmathbf{j})
+D_{\alpha_r\tau}\tilde{\mathcal{E}}(\tmmathbf{u}^{(0)},\cdots,\tmmathbf{u}^{(r-1)};\tmmathbf{u}) \\
&\text{s.t.}\quad  D_{\alpha_r\tau} u_{i} + \nabla \cdot  \mathbf{j}_i=0,
\qquad i=s_1+1,\cdots,s.
\end{aligned}
\end{equation}
Finally, we set $\tmmathbf{u}^{k+1}= \tmmathbf{u}^{(r)}$.

 \subsection{Connection to the standard RK scheme}
In the following, we show that the method can be rewritten in the standard form of an RK scheme when the discrete Rayleighian functionals are convex.
For simplicity, we assume that there is only one scalar unknown.
When the Rayleigh functionals $\widehat{\mathcal{R}}^{(j)}_{\alpha_j\tau}$ are convex functionals, the minimizer is unique and satisfies the Euler--Lagrange equations
\begin{equation}\label{e:RKtemp}
\begin{aligned}
&u^{(1)}-u^{(0)}=-\alpha_1\tau\xi^{-1} \frac{\delta \mathcal{E}}{\delta u}(u^{(1)}),\\
&u^{(2)}-\beta_{20} u^{(0)}-\beta_{21} u^{(1)}=-\alpha_2\tau \xi^{-1}\frac{\delta \mathcal{E}}{\delta u}(u^{(2)}),\\
&\cdots \\
&u^{(r)}-\beta_{r0} u^{(0)}-\cdots-\beta_{r,r-1} u^{(r-1)}=-\alpha_r \tau \xi^{-1}\frac{\delta \mathcal{E}}{\delta u}(u^{(r)}).
\end{aligned}
\end{equation}
We rewrite these equations in a compact form. Let
\[
\mathrm{F}=\left(\xi^{-1}\frac{\delta \mathcal{E}}{\delta u}(u^{(1)}), \xi^{-1}\frac{\delta \mathcal{E}}{\delta u}(u^{(2)}), \cdots,  \xi^{-1}\frac{\delta \mathcal{E}}{\delta u}(u^{(r)}) \right)^T.
\]
Let
$$
\mathrm{U}=\left(u^{(1)}-u^{(0)} ,u^{(2)}-u^{(0)}, \cdots,  u^{(r)}-u^{(0)} \right)^T.
$$
\rev{Note that} $\beta_{k0}=1-\sum_{j=1}^{k-1}\beta_{kj}$ for $k=2,\cdots,r$.
Equation~\eqref{e:RKtemp} can be rewritten as
\begin{equation}
\mathbf{B} \mathrm{U}=-\tau  \mathbf{C}  \mathrm{F},
\end{equation}
where $\mathbf{C}=\operatorname{diag}(\alpha_1,\alpha_2,\cdots,\alpha_r)$ and $\mathbf{B}$ is the lower triangular matrix given by
$$
\mathbf{B} =\left( \begin{matrix}
  1& & & & \\
  -\beta_{21} & 1 & & & \\
  -\beta_{31} &  -\beta_{32} &1 & & \\
  \vdots &\vdots & \ddots & \ddots & \\
  -\beta_{r1} & -\beta_{r2}  &\cdots & -\beta_{r,r-1} & 1
  \end{matrix}\right).
$$

Equation~\eqref{e:RKtemp} can be rewritten as
$$ \mathrm{U}=-\tau  \mathbf{B}^{-1}\mathbf{C}  \mathrm{F}.$$
Set $\mathbf{A}=\mathbf{B}^{-1}\mathbf{C}$, which is a lower triangular matrix with $a_{ij}=0$ whenever $i<j$.
Equation~\eqref{e:RKtemp} can be further reduced to
$ \mathrm{U}=-\tau  \mathbf{A} \mathrm{F}.$
More precisely,
\begin{equation}
\begin{aligned}\label{e:RKtemp2}
&  {u^{(1)}-u^{(0)}}=-\xi^{-1}\tau \Big(a_{11} \frac{\delta\tilde{\mathcal{E}}}{\delta u}(u^{(1)})\Big),\\
& {u^{(2)}-u^{(0)}}=-\xi^{-1}\tau\Big(a_{21} \frac{\delta\tilde{\mathcal{E}}}{\delta u}(u^{(1)}) +a_{22} \frac{\delta \tilde{\mathcal{E}}}{\delta u}(u^{(2)})\Big),\\
&\cdots \\
& {u^{(r)}-u^{(0)}}=-\xi^{-1}\tau \Big(a_{r1}   \frac{\delta\tilde{\mathcal{E}}}{\delta u}(u^{(1)})+\cdots +a_{rr}  \frac{\delta \tilde{\mathcal{E}}}{\delta u}(u^{(r)})\Big).
\end{aligned}
\end{equation}
A direct calculation gives
\begin{align*}
&a_{11}=\alpha_1;\\
&a_{21}=\beta_{21}a_{11},\quad  a_{22}=\alpha_2;\\
 &\cdots\\
&a_{r1}=\sum_{i=1}^{r-1} a_{i1}\beta_{ri}, 
\ a_{r2}=\sum_{i=2}^{r-1} a_{i2}\beta_{ri}, \cdots, a_{rr}=\alpha_r.
\end{align*}
The scheme~\eqref{e:RKtemp2} corresponds to a diagonally implicit Runge--Kutta scheme with the Butcher tableau
\begin{equation}
\begin{array}{c|cccc}
c_1&a_{11}& & &\\
c_2&a_{21}&a_{22}&  &\\
\vdots&\vdots&\vdots&\ddots& \\
c_r&a_{r1}&a_{r2}&\cdots &a_{rr} \\
\hline
&b_1&b_2&\cdots &b_r
\end{array}
\end{equation}
Here $c_i=\sum_{j=1}^i a_{ij}$, and we set $b_i=a_{ri}$ for $i=1,\cdots,r$. \rev{Note that} we need the condition $c_r=\sum_{i=1}^r b_i=1$.
\rev{Note that} the coefficients $\{ a_{ij} \mid 1\leq j\leq i\leq r \}$ can be determined uniquely by $\{\alpha_i \mid 1\leq i\leq r\}$ and $\{\beta_{i,j} \mid 1\leq j<i \leq r \}$. Meanwhile, the coefficients $\{\alpha_i \mid 1\leq i\leq r\}$ and $\{\beta_{i,j} \mid 1\leq j<i \leq r \}$ are also uniquely determined by $\{ a_{ij} \mid 1\leq j\leq i\leq r \}$.
Therefore, the standard order conditions for RK schemes (in the form of a Butcher tableau) \cite{hairer1993solving} can also be used to give definite order conditions for the coefficients $\{\alpha_i \mid 1\leq i\leq r\}$ and $\{\beta_{i,j} \mid 1\leq j<i \leq r \}$.

As given in Chapter II.2 of \cite{wanner1996solving}, the order conditions for a Runge--Kutta scheme (up to fourth order) are
\begin{align*}
&\mathrm{1st}. \quad \sum_j b_j=1;  \\ 
&\mathrm{2nd}. \quad  \sum_{jk} b_j a_{jk}=\frac{1}{2};\\
&\mathrm{3rd}. \quad  \sum_{jkl} b_j a_{jk}a_{jl} =\frac{1}{3}, \quad \sum_{jkl} b_j a_{jk}a_{kl} =\frac{1}{6}; \\
&\mathrm{4th}. \quad \sum_{jklm} b_j a_{jk}a_{jl}a_{jm} =\frac{1}{4}, 
\sum_{jklm} b_j a_{jk}a_{kl}a_{jm} =\frac{1}{8}, \quad \sum_{jklm} b_j a_{jk}a_{kl}a_{km} =\frac{1}{12},\\
&\qquad  \sum_{jklm} b_j a_{jk}a_{kl}a_{lm} =\frac{1}{24}.
\end{align*}
A first-order scheme needs to satisfy the first condition. A second-order scheme needs to satisfy the first two conditions, and so on.
Using the fact that $c_i=\sum_{j=1}^i a_{ij}$, we can simplify the above conditions as follows. Let
$\mathbf{b}=(b_1,b_2,\cdots,b_r)^T$ and $\mathbf{c}=(c_1,c_2,\cdots, c_r)^T$.
Let $\mathbf{b} \circ \mathbf{c}=(b_1c_1, \cdots, b_rc_r)^T$ denote the componentwise product, and let $\mathbf{c}^{\circ k}=(c_1^k, \cdots, c_r^k)^T$. The above order conditions can be rewritten as
\begin{equation}\label{e:new-fourth-conditions0}
\begin{aligned}
\quad \mathbf{b}^T\mathbf{1}&=1; & \quad \mathbf{b}^T\mathbf{c}&=\frac12; &
\mathbf{b}^T\mathbf{c}^{\circ2}&=\frac13,& \mathbf{b}^T\mathbf{A}\mathbf{c}&=\frac16;\\
\qquad \mathbf{b}^T\mathbf{c}^{\circ3}&=\frac14,
&\mathbf{b}^T(\mathbf{c}\circ\mathbf{A}\mathbf{c})&=\frac18,&
\mathbf{b}^T\mathbf{A}\mathbf{c}^{\circ2}&=\frac1{12},&
\mathbf{b}^T\mathbf{A}^2\mathbf{c}&=\frac1{24}.
\end{aligned}
\end{equation}
where $\mathbf{1}=(1,\cdots, 1)^T$.

\subsection{\rev{Energy stability}}
%
 In the following, we study the energy stability of the proposed RK-type scheme in Section 5.1.
 
 We introduce the matrix
 $$
 \mathbf{D}=\mathbf{C}^{-1}\left(\mathbf{B}-\frac{1}{2}\mathbf{I}\right)
 =\left( \begin{matrix}
 \frac{1}{2\alpha_1}& & & & \\
 -\frac{\beta_{21} }{\alpha_2}& \frac{1}{2\alpha_2}& & & \\
   -\frac{\beta_{31}}{\alpha_3} &  -\frac{\beta_{32}}{\alpha_3} &\frac{1}{2\alpha_3}& & \\
 \vdots &\vdots &  \ddots& \ddots & \\
 -\frac{\beta_{r1} }{\alpha_r}& -\frac{\beta_{r2}}{\alpha_r}  &\cdots & -\frac{\beta_{r,r-1}}{\alpha_r} & \frac{1}{2\alpha_r}
 \end{matrix}\right).
 $$
 Let
 $$
 \mathbf{E}=  \left( \begin{matrix}
 0& 1& & & \\
 & 0 &1 & & \\
  & & \ddots & \ddots & \\
 &  & &0 &1 \\
  &  & &  & 0
 \end{matrix}\right)\in \mathbb{R}^{r\times r},
 $$
 and
 \begin{align*}
 \mathbf{F}
 &=\mathbf{D}+\mathbf{E}\big(\operatorname{diag}(\mathbf{D})-\mathbf{D}\big)
 -\mathbf{E}\operatorname{diag}(\mathbf{D})\mathbf{E}^T\\
 &=(\mathbf{I}-\mathbf{E})\big(\mathbf{D}-\operatorname{diag}(\mathbf{D})\big)
 +\operatorname{diag}(\mathbf{D})
 -\mathbf{E}\operatorname{diag}(\mathbf{D})\mathbf{E}^T.
 \end{align*}
 Let $\tmmathbf{\zeta}= (\zeta_1,\cdots,\zeta_r)^T$. Define the quadratic form
 \begin{align*}
 Q(\zeta_1,\cdots,\zeta_r)=\tmmathbf{\zeta}^T \mathbf{F}\tmmathbf{\zeta}.
 \end{align*}
   
 
 \begin{mytheorem}
 Suppose that the coefficients $\{\alpha_i\}$ and $\{\beta_{ij}\}$ in the RK schemes \eqref{e:RK1}--\eqref{e:RKr}
 satisfy the condition that the symmetric part of the matrix $\mathbf{F}$ is positive definite. \revred{Assume that all stage minimizers exist, that the same functional $\tilde{\mathcal E}$ is used throughout the step, and that the previous stage is an admissible competitor at each minimization.} Then we have
 \begin{equation}
 \tilde{\mathcal{E}}(\tmmathbf{u}^{k+1})-\tilde{\mathcal{E}}(\tmmathbf{u}^k)
 \leq \revred{-{2}{\tau}} \tilde{\Phi}_{\tau} \leq 0,
 \end{equation}
 where
 \begin{align*}
   \tilde{\Phi}_{\tau}
   =&\sum_{i=1}^{s_1 }\int_{\Omega}\frac{\xi_i}{2\tau^2}
   Q\big(u_i^{(1)}-u_i^{(0)},\cdots, u_{i}^{(r)}-u_{i}^{(0)}\big) \tmop{dx}\\
   &+ \sum_{i=s_1+1}^{s }\int_{\Omega}\frac{1}{2M_i\tau^2}
   Q\big(\mathcal{A}(u_i^{(1)}-u_i^{(0)}),\cdots,
   \mathcal{A}(u_{i}^{(r)}-u_{i}^{(0)})\big) \tmop{dx}.
 \end{align*}
 \end{mytheorem}

\begin{proof}
\revred{We compare each stage minimizer with the preceding stage. For conserved components, the flux associated with a mean-zero stage increment $w$ minimizes the quadratic dissipation and is $\mathcal A w/(\alpha_m\tau)$. Here $\mathcal A=-\nabla\Delta^{-1}$ uses the mean-zero Neumann inverse under no-flux boundary conditions, or the mean-zero periodic inverse in the periodic case. The fixed coefficients in the dissipation functional allow the fluxes to be eliminated in this way. At the first stage, comparison with $\mathbf u^{(0)}$ and zero flux gives}
\begin{equation}
\tilde{\mathcal{E}}(\tmmathbf{u}^{(1)})-\tilde{\mathcal{E}}(\tmmathbf{u}^{(0)})
\leq \revred{-}\sum_{i=1}^{s_1}\int_\Omega \frac{\xi_i}{2}
\frac{|u_i^{(1)}-u_i^{(0)}|^2}{\alpha_1\tau}\dx
\revred{-}\sum_{i=s_1+1}^{s}\int_\Omega \frac{1}{2M_i}
\frac{|\mathcal{A}(u_i^{(1)}-u_i^{(0)})|^2}{\alpha_1\tau}\dx.
\end{equation}
\revred{At stage 2, using $\mathbf u^{(1)}$ and its corresponding admissible flux as the competitor gives}
\begin{align*}
&\frac{\tilde{\mathcal{E}}(\tmmathbf{u}^{(2)})-\tilde{\mathcal{E}}(\tmmathbf{u}^{(1)})}{\alpha_2\tau}
+\sum_{i=1}^{s_1}\int_\Omega\frac{\xi_i}{2}
\frac{\big(\beta_{21}(u_i^{(2)}-u_i^{(1)})+\beta_{20}(u_i^{(2)}-u_i^{(0)})\big)^2}{\alpha_2^2\tau^2}\dx\\
&+\sum_{i=s_1+1}^{s}\int_\Omega\frac{1}{2M_i}
\frac{\big(\beta_{21}\mathcal{A}(u_i^{(2)}-u_i^{(1)})+\beta_{20}\mathcal{A}(u_i^{(2)}-u_i^{(0)})\big)^2}{\alpha_2^2\tau^2}\dx\\
&\leq \sum_{i=1}^{s_1}\int_\Omega\frac{\xi_i}{2}
\frac{\big(\beta_{20}(u_i^{(1)}-u_i^{(0)})\big)^2}{\alpha_2^2\tau^2}\dx
+\sum_{i=s_1+1}^{s}\int_\Omega\frac{1}{2M_i}
\frac{\big(\beta_{20}\mathcal{A}(u_i^{(1)}-u_i^{(0)})\big)^2}{\alpha_2^2\tau^2}\dx.
\end{align*}
This leads to
\begin{align}
\tilde{\mathcal{E}}(\tmmathbf{u}^{(2)})-\tilde{\mathcal{E}}(\tmmathbf{u}^{(1)})
&+\sum_{i=1}^{s_1}\int_\Omega\frac{\xi_i}{2}
\frac{\big((u_i^{(2)}-u_i^{(0)})-\beta_{21}(u_i^{(1)}-u_i^{(0)})\big)^2}{\alpha_2\tau}\dx\nonumber\\
&+\sum_{i=s_1+1}^{s}\int_\Omega\frac{1}{2M_i}
\frac{\big(\mathcal{A}(u_i^{(2)}-u_i^{(0)})-\beta_{21}\mathcal{A}(u_i^{(1)}-u_i^{(0)})\big)^2}{\alpha_2\tau}\dx\nonumber\\
&\leq \sum_{i=1}^{s_1}\int_\Omega\frac{\xi_i}{2}
\frac{\big((1-\beta_{21})(u_i^{(1)}-u_i^{(0)})\big)^2}{\alpha_2\tau}\dx\nonumber\\
&+\sum_{i=s_1+1}^{s}\int_\Omega\frac{1}{2M_i}
\frac{\big((1-\beta_{21})\mathcal{A}(u_i^{(1)}-u_i^{(0)})\big)^2}{\alpha_2\tau}\dx.
\end{align}

\revred{Similarly, comparison with $\mathbf u^{(r-1)}$ at stage $r$ gives}
\begin{align}
\tilde{\mathcal{E}}(\tmmathbf{u}^{(r)})&-\tilde{\mathcal{E}}(\tmmathbf{u}^{(r-1)})
+\sum_{i=1}^{s_1}\int_\Omega\frac{\xi_i}{2}
\frac{\big((u_i^{(r)}-u_i^{(0)})-\sum_{l=1}^{r-1}\beta_{rl}(u_i^{(l)}-u_i^{(0)})\big)^2}{\alpha_r\tau}\dx\nonumber\\
&+\sum_{i=s_1+1}^{s}\int_\Omega\frac{1}{2M_i}
\frac{\big(\mathcal{A}(u_i^{(r)}-u_i^{(0)})-\sum_{l=1}^{r-1}\beta_{rl}\mathcal{A}(u_i^{(l)}-u_i^{(0)})\big)^2}{\alpha_r\tau}\dx\nonumber\\
&\leq \sum_{i=1}^{s_1}\int_\Omega\frac{\xi_i}{2}
\frac{\big((u_i^{(r-1)}-u_i^{(0)})-\sum_{l=1}^{r-1}\beta_{rl}(u_i^{(l)}-u_i^{(0)})\big)^2}{\alpha_r\tau}\dx\nonumber\\
&+\sum_{i=s_1+1}^{s}\int_\Omega\frac{1}{2M_i}
\frac{\big(\mathcal{A}(u_i^{(r-1)}-u_i^{(0)})-\sum_{l=1}^{r-1}\beta_{rl}\mathcal{A}(u_i^{(l)}-u_i^{(0)})\big)^2}{\alpha_r\tau}\dx.
\end{align}

We define $\upsilon_i^{(l)}=u_i^{(l)}-u_i^{(0)}$. 
Then the above inequalities reduce to
\begin{align*}
\tilde{\mathcal{E}}(\tmmathbf{u}^{(1)})-\tilde{\mathcal{E}}(\tmmathbf{u}^{(0)})
&\leq \revred{-}\sum_{i=1}^{s_1}\int_\Omega\frac{\xi_i}{2}
\frac{|\upsilon_i^{(1)}|^2}{\alpha_1\tau}\dx
\revred{-}\sum_{i=s_1+1}^{s}\int_\Omega\frac{1}{2M_i}
\frac{|\mathcal{A}\upsilon_i^{(1)}|^2}{\alpha_1\tau}\dx,\\
\tilde{\mathcal{E}}(\tmmathbf{u}^{(2)})-\tilde{\mathcal{E}}(\tmmathbf{u}^{(1)})
&\leq -\sum_{i=1}^{s_1}\int_\Omega\frac{\xi_i}{2}
\frac{\big(\upsilon_i^{(2)}-\beta_{21}\upsilon_i^{(1)}\big)^2
-\big((1-\beta_{21})\upsilon_i^{(1)}\big)^2}{\alpha_2\tau}\dx\\
&\quad-\sum_{i=s_1+1}^{s}\int_\Omega\frac{1}{2M_i}
\frac{\big(\mathcal{A}\upsilon_i^{(2)}-\beta_{21}\mathcal{A}\upsilon_i^{(1)}\big)^2
-\big((1-\beta_{21})\mathcal{A}\upsilon_i^{(1)}\big)^2}{\alpha_2\tau}\dx,
\end{align*}
and
\begin{align*}
&\tilde{\mathcal{E}}(\tmmathbf{u}^{(r)})-\tilde{\mathcal{E}}(\tmmathbf{u}^{(r-1)})
\leq -\sum_{i=1}^{s_1}\int_\Omega\frac{\xi_i}{2}
\frac{\big(\upsilon_i^{(r)}-\sum_{l=1}^{r-1}\beta_{rl}\upsilon_i^{(l)}\big)^2
-\big(\upsilon_i^{(r-1)}-\sum_{l=1}^{r-1}\beta_{rl}\upsilon_i^{(l)}\big)^2}{\alpha_r\tau}\dx\\
&\quad-\sum_{i=s_1+1}^{s}\int_\Omega\frac{1}{2M_i}
\frac{\big(\mathcal{A}\upsilon_i^{(r)}-\sum_{l=1}^{r-1}\beta_{rl}\mathcal{A}\upsilon_i^{(l)}\big)^2
-\big(\mathcal{A}\upsilon_i^{(r-1)}-\sum_{l=1}^{r-1}\beta_{rl}\mathcal{A}\upsilon_i^{(l)}\big)^2}{\alpha_r\tau}\dx.
\end{align*}

We consider the variables with index $i$ and denote $\zeta_j=\upsilon_i^{(j)}$. Here we omit the index $i$ for simplicity. The other terms follow similarly.
Let $I_1=\alpha_1^{-1}\zeta_1^2$.
\begin{align*}
I_2
&=\alpha_2^{-1}\big(\zeta_2^2+(2\beta_{21}-1)\zeta_1^2-2\beta_{21}\zeta_1\zeta_2\big),
\end{align*}
and
\begin{align*}
I_r
&=\alpha_r^{-1}\Big(\zeta_r^2+(2\beta_{r,r-1}-1)\zeta_{r-1}^2
-2\sum_{l=1}^{r-1}\beta_{rl}\zeta_r\zeta_l
+2\sum_{l=1}^{r-2}\beta_{rl}\zeta_{r-1}\zeta_l\Big).
\end{align*}
Summing all of them together, we have
\[
\sum_{j=1}^r I_j=2Q(\zeta_1,\cdots,\zeta_r).
\]
Using this equation and summing the energy inequalities, we obtain
\begin{align*}
\tilde{\mathcal{E}}(\tmmathbf{u}^{(r)})-\tilde{\mathcal{E}}(\tmmathbf{u}^{(0)})
&\leq -\sum_{i=1}^{s_1}\int_\Omega\revred{\frac{\xi_i}{\tau}}
Q(\upsilon_i^{(1)},\cdots,\upsilon_i^{(r)})\dx\\
&\quad-\sum_{i=s_1+1}^{s}\int_\Omega\revred{\frac{1}{M_i\tau}}
Q(\mathcal{A}\upsilon_i^{(1)},\cdots,\mathcal{A}\upsilon_i^{(r)})\dx\\
&\revred{=-{2}{\tau}\tilde{\Phi}_{\tau}}\leq 0.
\end{align*}
Here we have used the fact that the symmetric part of $\mathbf{F}$ is positive definite, so that $Q$ is a positive quadratic form. \rev{This completes the proof.}
\end{proof}

%

\begin{remark}
As for BDF-type numerical schemes, we do not specify $\tilde{\mathcal{E}}$ in this section. Nevertheless, $\tilde{\mathcal{E}}$
can be chosen as in Table~\ref{tab:EngyDiss}. This leads to the RK extension of the numerical schemes as discussed in Section 3. Similarly, the unconditional stability results in Corollary~\ref{coro:3.1} can be adapted to RK-type schemes. 
\end{remark}
  
 \subsection{Examples}
The theoretical framework can be used to derive some new RK schemes. For simplicity, we consider only diagonally implicit Runge--Kutta (DIRK) schemes.
For example, to obtain an $r$-stage fourth-order DIRK scheme, we can maximize the minimum eigenvalue of the matrix $\mathbf{F}+\mathbf{F}^T$ with respect to $a_{ij}$ ($r\geq i\geq j\geq 1$), subject to the order conditions in \eqref{e:new-fourth-conditions0}. If the minimum eigenvalue is positive (or larger than some threshold), we adopt the matrix $\mathbf{A}$ as a suitable coefficient matrix.
In this way, we can compute the matrices $\mathbf{B}$ and $\mathbf{C}$ to obtain the variational scheme described in Section 5.1. \rev{Examples are given below.}
\rev{We present examples of schemes of orders two through four. Higher-order RK schemes can be constructed in a similar way.}

\subsubsection{\rev{SDIRK schemes}}
We first derive some singly diagonally implicit Runge--Kutta (SDIRK) schemes.
We impose $\mathbf{C}=a\mathbf{I}$, so that every stage has the same implicit coefficient. Given a lower triangular matrix $\mathbf{A}$ with diagonal entries equal to $a>0$, we recover the required coefficients exactly from the relations
\begin{equation}\label{e:new-BC}
\mathbf{C}=a\mathbf{I},\qquad
\mathbf{B}=a\mathbf{A}^{-1}.
\end{equation}

\begin{example}[A one-parameter second-order SDIRK family]
\label{ex:new-sdirk2}
\end{example}
For $\theta>0$, define
\begin{equation}\label{e:new-sdirk2-A}
\mathbf{A}(\theta)=
\begin{pmatrix}
\frac29&0&0\\[1mm]
\frac{2\theta}{9}&\frac29&0\\[1mm]
\frac79-\frac{17}{36\theta}&\frac{17}{36\theta}&\frac29
\end{pmatrix},\qquad \mathbf{C}=\frac29\mathbf{I}.
\end{equation}
Its last row defines $\mathbf{b}^T$, and
$\mathbf{c}=(2/9,\,2(\theta+1)/9,\,1)^T$.
\rev{Direct calculation shows that} the second-order conditions
$\mathbf{b}^T\mathbf{1}=1$ and $\mathbf{b}^T\mathbf{c}=1/2$ hold for every
$\theta>0$.
Set $s=17/(8\theta)$ and $v=11/8-s$. We can compute
\begin{equation}\label{e:new-sdirk2-S}
\frac29(\mathbf{F}+\mathbf{F}^T)= 
\begin{pmatrix}
2\theta&v-\theta&-v\\
v-\theta&2s&-s\\
-v&-s&1
\end{pmatrix}.
\end{equation}
The leading principal minors of the above matrix are
\[
2\theta,\qquad
\frac{17}{2}-\left(\theta+\frac{17}{8\theta}-\frac{11}{8}\right)^2,
\qquad
\frac{85}{32}-\left(\theta+\frac{17}{8\theta}-\frac{11}{8}\right)^2.
\]
By requiring the third minor to be positive, we obtain the exact admissible interval
\begin{equation}\label{e:new-sdirk2-interval}
\theta_-<\theta<\theta_+,
\end{equation}
with $\theta_-=\frac{U-\sqrt{U^2-17/2}}{2}\approx1.13879796$ and
$\theta_+=\frac{U+\sqrt{U^2-17/2}}{2}\approx 1.86600264$. Here
$U=\frac{11}{8}+\sqrt{\frac{85}{32}}$.

A particularly simple member is $\theta=3/2$, for which
\begin{equation}\label{e:new-sdirk2-BC}
\mathbf{B}=\begin{pmatrix}
1&0&0\\-\frac32&1&0\\\frac1{24}&-\frac{17}{12}&1
\end{pmatrix},\qquad
\mathbf{C}=\frac29\mathbf{I},\qquad
b^T=\left(\frac{25}{54},\frac{17}{54},\frac29\right).
\end{equation}
Here the smallest eigenvalue of $\mathbf{F}+\mathbf{F}^T$ is
approximately $0.12896808$.

\begin{example}[A six-stage, third-order SDIRK scheme]
\label{ex:new-sdirk3}
\end{example}
Take $a=1/9$ in \eqref{e:new-BC}, and let
\begin{equation}\label{e:new-sdirk3-A}
\mathbf{A}=\begin{pmatrix}
\frac19&0&0&0&0&0\\[1mm]
\frac{13}{90}&\frac19&0&0&0&0\\[1mm]
\frac{19}{90}&\frac4{45}&\frac19&0&0&0\\[1mm]
\frac{11}{45}&\frac{13}{90}&\frac{13}{90}&\frac19&0&0\\[1mm]
\frac{19}{90}&\frac16&\frac{19}{90}&\frac19&\frac19&0\\[1mm]
\frac{17}{90}&w_2&w_3&w_4&w_5&\frac19
\end{pmatrix},
\end{equation}
where the exact final-row coefficients are
\[
w_2=\frac{908611}{6939450},\quad
w_3=\frac{981551}{4163670},\quad
w_4=\frac{4101877}{20818350},\quad
w_5=\frac{40534}{297405}.
\]
The stage abscissas are
\[
\mathbf{c}=\left(\frac19,\frac{23}{90},\frac{37}{90},\frac{29}{45},
\frac{73}{90},1\right)^T.
\]
With $\mathbf{A}=\mathbf{B}^{-1}\mathbf{C}$, exact rational arithmetic gives
\begin{equation}\label{e:rk-third-order-check}
\mathbf{c}_6=1,\qquad \mathbf{b}^T\mathbf{1}=1,\qquad
\mathbf{b}^T\mathbf{c}=\frac12,\qquad
\mathbf{b}^T\mathbf{c}^{\circ2}=\frac13,\qquad
\mathbf{b}^T\mathbf{A}\mathbf{c}=\frac16.
\end{equation}
These are all the Runge--Kutta order conditions through order three. We can check that
the four identities in \eqref{e:rk-third-order-check} hold exactly. However, the fourth-order condition fails, since
$\mathbf{b}^T\mathbf{c}^{\circ3}-\frac14
\ne0.$
Thus, this scheme has order exactly three.
Numerically, the minimal eigenvalue of $\mathbf{F}+\mathbf{F}^T$ is
$\lambda_{\min} \approx0.09564277$.

\begin{example}[A twelve-stage, fourth-order SDIRK scheme]
\label{sec:new-sdirk4}
\end{example}
Set
\begin{equation}\label{e:new-sdirk4-block}
\mathbf{A}=\begin{pmatrix}\mathbf{A}_0&0\\\mathbf{w}^T&a\end{pmatrix},
\end{equation}
where $\mathbf{w}\in\mathbb{Q}^{11}$, and $\mathbf{A}_0$ is given by
\begingroup\scriptsize\setlength{\arraycolsep}{2.5pt}
\setcounter{MaxMatrixCols}{11}
\begin{equation}\label{e:new-sdirk4-T}
\mathbf{A}_0=10^{-4}\begin{pmatrix}
614&0&0&0&0&0&0&0&0&0&0\\
646&614&0&0&0&0&0&0&0&0&0\\
998&328&614&0&0&0&0&0&0&0&0\\
1119&638&428&614&0&0&0&0&0&0&0\\
1053&517&746&715&614&0&0&0&0&0&0\\
939&755&922&853&303&614&0&0&0&0&0\\
1097&757&981&928&459&215&614&0&0&0&0\\
997&719&938&1222&625&461&681&614&0&0&0\\
821&809&974&961&871&371&1014&747&614&0&0\\
786&601&852&970&703&462&1119&1148&698&614&0\\
840&711&636&954&837&555&909&1180&975&725&614
\end{pmatrix}.
\end{equation}
\endgroup
\revred{For an exact specification, set $a=614/10000$ and fix
$w_2=777/10000$, $w_3=827/10000$, and $w_6=636/10000$.
The remaining eight entries of $\mathbf w$ are the unique rational solution of the eight order conditions in \eqref{e:new-fourth-conditions0}, with $\mathbf b^T=(\mathbf w^T,a)$ and $c_{12}=1$. Direct calculations lead to
}
\begin{align*}
\mathbf{b}^T=(\mathbf{w}^T,a)\approx
(&0.09760495,0.07770000,0.08270000,0.06743310,\\
&0.06791970,0.06360000,0.08595871,0.12478307,\\
&0.10441869,0.10182391,0.06465787,0.06140000).
\end{align*}
We can verify that the order conditions~\eqref{e:new-fourth-conditions0} are satisfied up to fourth order but fail at higher orders.
Furthermore, we can check that the minimum eigenvalue of $\mathbf{F}+\mathbf{F}^T$
is $\lambda_{\min} \approx0.02735383$.

 \subsubsection{DIRK schemes}
%
We can also construct more general diagonally implicit Runge--Kutta (DIRK) schemes.
\begin{example}[A three-stage second-order DIRK scheme]
\label{ex:zeg-new-second}
\end{example}
We choose
\begin{align*}
&\mathbf{A}=\begin{pmatrix}
1/5&0&0\\3/10&1/4&0\\73/160&3/10&39/160
\end{pmatrix},\qquad
\mathbf{B}=\begin{pmatrix}
1&0&0\\-3/2&1&0\\-77/160&-6/5&1
\end{pmatrix},\\
&\mathbf{C}=\operatorname{diag}(1/5,1/4,39/160).
\end{align*}
Then $\mathbf{c}=(1/5,11/20,1)^T$, $\mathbf{b}^T\mathbf{1}=1$, and $\mathbf{b}^T\mathbf{c}=1/2$.
A third-order condition fails, so the scheme is of order exactly two.
We can also verify that the minimum eigenvalue of $\mathbf{F}+\mathbf{F}^T$ is positive.

In the following, we present a third-order scheme and a fourth-order scheme in a unified form.
For an $r$-stage DIRK scheme, we set
\begin{equation}\label{e:zeg-new-block}
 \mathbf{A}=\begin{pmatrix}\mathbf{A}_0&0\\\mathbf{w}^T&a\end{pmatrix},\qquad
 \mathbf{A}_0\in\mathbb{Q}^{(r-1)\times(r-1)}.
\end{equation}

\begin{example}[A six-stage third-order DIRK scheme]
\label{ex:zeg-new-3-6}
\end{example}
The rational matrix $\mathbf{A}_0$ is given by
\begingroup\setlength{\arraycolsep}{2.2pt}
\setcounter{MaxMatrixCols}{5}
\[
\mathbf{A}_0=10^{-3}\begin{pmatrix}
87&0&0&0&0\\
108&105&0&0&0\\
189&68&126&0&0\\
190&169&128&135&0\\
168&150&235&126&115
\end{pmatrix}.
\]
\endgroup
\rev{Note that} the third-order conditions include the first four equations in \eqref{e:new-fourth-conditions0}.
We fix the following entries of $\mathbf{w}$ (with indices starting at one):
\[
w_{2}=\frac{67}{500},\qquad w_{5}=\frac{81}{500}.
\]
The remaining three entries of $\mathbf{w}$, together with $a$, are determined uniquely by the order conditions. Finally, we have
\begin{align*}
\mathbf{b}^T={}&(242787920322857/1641139546386000,
      67/500,
      385955276578619/1641139546386000,\\
      & 87917058905063/410284886596500,
      81/500,
      3644808502792/34190407216375).
\end{align*}
Numerically, the minimum eigenvalue of $\mathbf{F}+\mathbf{F}^T$ is given by $\lambda_{\min}\approx 0.01696343$.
All order conditions through order three hold exactly, while a fourth-order condition fails.

%
%

\begin{example}[A ten-stage fourth-order DIRK scheme]
\label{ex:zeg-new-4-10}
\end{example}
The matrix $\mathbf{A}_0$ in \eqref{e:zeg-new-block} is given by
\begingroup\scriptsize\setlength{\arraycolsep}{2.2pt}
\setcounter{MaxMatrixCols}{9}
\[
\mathbf{A}_0=10^{-5}\begin{pmatrix}
5366&0&0&0&0&0&0&0&0\\
6146&6620&0&0&0&0&0&0&0\\
10892&4352&6956&0&0&0&0&0&0\\
10858&8124&6864&7043&0&0&0&0&0\\
10113&9364&12564&5018&7446&0&0&0&0\\
9217&8862&13331&11444&6154&7479&0&0&0\\
8492&8797&11959&11738&12880&7437&7390&0&0\\
7725&8765&10768&11074&11975&13979&7676&6849&0\\
7973&7874&10685&10366&11600&13742&13457&7095&5974
\end{pmatrix}.
\]
\endgroup
We fix the following entries of $\mathbf{w}$ (with indices starting at one):
\[
w_{4}=\frac{10099}{100000},\qquad w_{5}=\frac{10661}{100000}.
\]
\revred{The remaining seven entries of $\mathbf{w}$, together with $a$, are determined uniquely by the eight order conditions through order four} in \eqref{e:new-fourth-conditions0}.
Finally, we have
\begin{align*}
\mathbf{b}^T\approx{}&(0.08825320,
      0.10365161,
      0.08871954,0.10099,0.10661,\\
      & 0.12927405, 0.13275845,
      0.10843593,0.08287701,
      0.05843021).
\end{align*}
Numerically, the minimum eigenvalue of $\mathbf{F}+\mathbf{F}^T$ is given by
$\lambda_{\min}\approx 0.09298566$.
All order conditions through order four hold exactly, and one can check that at least one of the fifth-order conditions fails.

\section{\revred{Numerical experiments}}
\begin{numericalrevision}
\emergencystretch=1em
We do numerical experiments for the six stiffly accurate RK schemes specified in the previous section. For simplicity, we choose $\tilde{\mathcal{E}}={\mathcal{E}}$.
Then we solve an implicit problem in each stage by a Newton type method.
Table~\ref{tab:rk-implementation} identifies the methods used in the experiments.
In the SDIRK2 scheme, we choose $\theta=3/2$. For the fourth-order schemes, the final rows are recovered by exact solution of the order conditions, rather than by using rounded decimal coefficients. 

\begin{table}[htbp]
\ifshowrevisions\color{black}\fi
\centering
\begin{tabular}{lrrr}\toprule
Method & Order & Stages & $\lambda_{\min}(\mathbf F+\mathbf F^T)$\\\midrule
SDIRK2 & 2 & 3 & $0.12896808$\\
SDIRK3 & 3 & 6 & $0.09564277$\\
SDIRK4 & 4 & 12 & $0.02735383$\\
DIRK2 & 2 & 3 & $0.12689470$\\
DIRK3 & 3 & 6 & $0.01696343$\\
DIRK4 & 4 & 10 & $0.09298566$\\
\bottomrule\end{tabular}
\caption{\revred{RK schemes implemented in the package. Eigenvalues are numerical summaries; positivity is checked with exact rational arithmetic.}}
\label{tab:rk-implementation}
\end{table}


\subsection{One-dimensional Allen--Cahn convergence test}
On $[0,2\pi)$ with periodic boundary conditions, we solve
\[
 u_t=u_{xx}-F'(u),\qquad F(u)=u^2(1-u)^2,
 \qquad u(x,0)=0.4+0.15\cos x+0.05\sin(2x)
\]
up to $T=1$. We use $N=64$ equispaced Fourier collocation points. With the discrete Fourier transform denoted by $\mathcal F$, the discrete Laplacian is
\[
 L=-\mathcal F^{-1}\operatorname{diag}(k^2)\mathcal F,
 \qquad k=(0,1,\ldots,N/2-1,-N/2,\ldots,-1).
\]
In particular, the constant mode is retained with eigenvalue zero. 
The discrete energy is 
\[
\begin{aligned}
 E_N(U)&=\Delta x\left(-\tfrac12 U^TLU+\sum_jF(U_j)\right).
\end{aligned}
\]
Since $F''\geq-1$, each stage objective is strictly convex if $q=\tau a_{ii}<1$. The largest $q$ among these tests is $0.0625$, so the optimization problem in each stage has a unique minimizer, which can be computed by solving the Euler-Langrange equation with the following form 
\begin{equation}\label{eq:ac-implemented-stage}
 (I-\tau a_{ii}L)Y_i+\tau a_{ii}f(Y_i)
 =U^n+\tau \sum_{j<i}a_{ij}\big(LY_j-f(Y_j)\big).
\end{equation}
where $f(Y)=2Y-6Y^2+4Y^3$. 
The Laplacian is applied by FFT, and Newton corrections are obtained using the analytic Jacobian. 

An independent fifth-order Radau IIA solver computes the reference on $N=128$ points, using 
the time step $1/512$. Restriction of the solution to every other node gives $U_*$ on the test grid. 
For $\tau =T/n$, $n=4,8,16,32,64,128$, we report
\[
 e_n=\left(\Delta x\sum_j|U_j^n(T)-U_{*,j}(T)|^2\right)^{1/2},
 \qquad p_n=\log_2(e_{n/2}/e_n).
\]
 Tables~\ref{tab:ac-sdirk-data}--\ref{tab:ac-dirk-data} show the recomputed errors. The finest-grid rates range from $1.9995$ to $1.9997$ for the second-order schemes, $3.0101$ to $3.0103$ for the third-order schemes, and $4.0119$ to $4.0124$ for the fourth-order schemes. 

\begin{table}[htbp]
\ifshowrevisions\color{black}\fi
\centering\small
\begin{tabular}{r*{6}{r}}\toprule
 & \multicolumn{2}{c}{SDIRK2} & \multicolumn{2}{c}{SDIRK3} & \multicolumn{2}{c}{SDIRK4}\\
\cmidrule(lr){2-3}\cmidrule(lr){4-5}\cmidrule(lr){6-7}
Steps $n$ & Error & Rate & Error & Rate & Error & Rate\\\midrule
4 & $3.906\times10^{-4}$ & --- & $1.890\times10^{-5}$ & --- & $1.106\times10^{-6}$ & ---\\
8 & $9.764\times10^{-5}$ & 2.000 & $2.072\times10^{-6}$ & 3.189 & $5.994\times10^{-8}$ & 4.206\\
16 & $2.445\times10^{-5}$ & 1.998 & $2.437\times10^{-7}$ & 3.088 & $3.502\times10^{-9}$ & 4.097\\
32 & $6.119\times10^{-6}$ & 1.998 & $2.958\times10^{-8}$ & 3.042 & $2.118\times10^{-10}$ & 4.047\\
64 & $1.531\times10^{-6}$ & 1.999 & $3.644\times10^{-9}$ & 3.021 & $1.303\times10^{-11}$ & 4.023\\
128 & $3.829\times10^{-7}$ & 1.999 & $4.523\times10^{-10}$ & 3.010 & $8.075\times10^{-13}$ & 4.012\\
\bottomrule\end{tabular}
\caption{\revred{The final-time discrete $L^2$ errors and observed rates for the SDIRK schemes for the AC equation.}}
\label{tab:ac-sdirk-data}
\end{table}
\begin{table}[htbp]
\ifshowrevisions\color{black}\fi
\centering\small
\begin{tabular}{r*{6}{r}}\toprule
 & \multicolumn{2}{c}{DIRK2} & \multicolumn{2}{c}{DIRK3} & \multicolumn{2}{c}{DIRK4}\\
\cmidrule(lr){2-3}\cmidrule(lr){4-5}\cmidrule(lr){6-7}
Steps $n$ & Error & Rate & Error & Rate & Error & Rate\\\midrule
4 & $3.990\times10^{-4}$ & --- & $1.862\times10^{-5}$ & --- & $1.095\times10^{-6}$ & ---\\
8 & $9.948\times10^{-5}$ & 2.004 & $2.046\times10^{-6}$ & 3.186 & $5.898\times10^{-8}$ & 4.214\\
16 & $2.488\times10^{-5}$ & 1.999 & $2.409\times10^{-7}$ & 3.086 & $3.433\times10^{-9}$ & 4.103\\
32 & $6.224\times10^{-6}$ & 1.999 & $2.926\times10^{-8}$ & 3.042 & $2.072\times10^{-10}$ & 4.050\\
64 & $1.557\times10^{-6}$ & 1.999 & $3.606\times10^{-9}$ & 3.020 & $1.273\times10^{-11}$ & 4.025\\
128 & $3.893\times10^{-7}$ & 2.000 & $4.476\times10^{-10}$ & 3.010 & $7.889\times10^{-13}$ & 4.012\\
\bottomrule\end{tabular}
\caption{\revred{The  final-time discrete $L^2$ errors and observed rates for the DIRK schemes for the Allen--Cahn equation.}}
\label{tab:ac-dirk-data}
\end{table}

In every tests, the discrete energy $E_N$ always decreases with respect to time.
 Figure~\ref{fig:oned-energy} shows the energy history for the ten-stage DIRK4 scheme with 128 steps. 
\begin{figure}[htbp]
\centering
\includegraphics[width=0.80\linewidth]{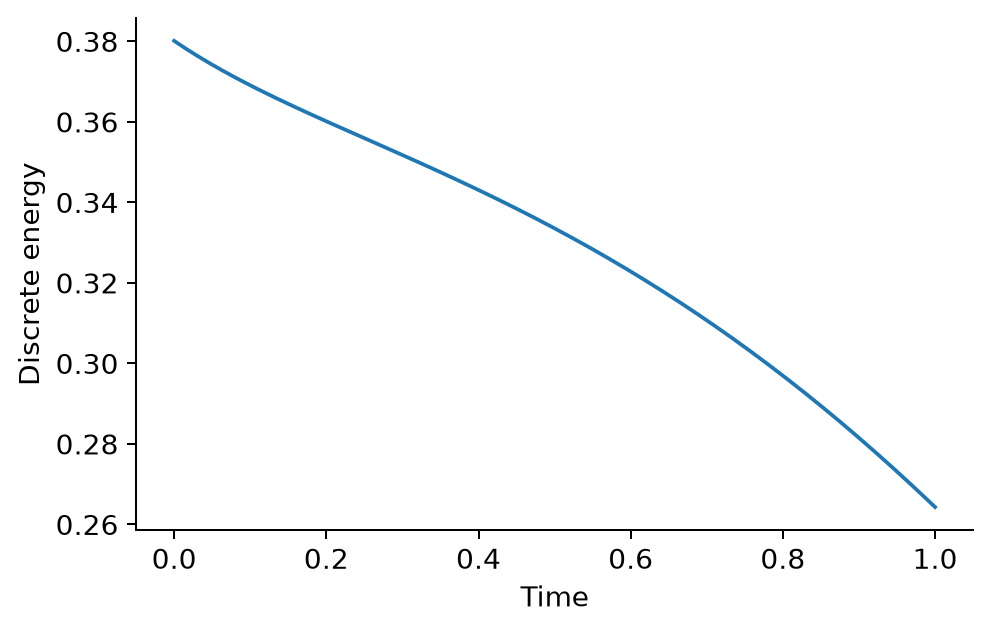}
\caption{\revred{Allen--Cahn discrete energy for DIRK4 on $N=64$ points with $h=1/128$.}}
\label{fig:oned-energy}
\end{figure}

\subsection{Two-dimensional Cahn--Hilliard equation}
On the periodic square $\Omega=[0,4\pi)^2$, we solve
\begin{equation}\label{eq:ch2d-model}
 \partial_tu=M\Delta\mu,\qquad
 \mu=-\varepsilon^2\Delta u+F'(u),\qquad F(u)=u^2(1-u)^2,
\end{equation}
with $M=1$, $\varepsilon=0.1$, and $T=20$. On the $256\times256$ collocation grid, the initial values are
\begin{equation}\label{eq:ch2d-random-data}
 (U_0)_{jk}=\tfrac12+0.05(\eta_{jk}-\bar\eta),
\end{equation}
where $\eta_{jk}$ are independent standard-normal samples generated by NumPy's PCG64 generator, 
and $\bar\eta$ is their grid mean. 

We solve the discrete problem using the ten-stage DIRK4 scheme and $\tau=0.1$. In each stage, the convex optimization problem corresponds to a nonlinear equation with the following form
\[
 Y_i-\tau a_{ii}ML\big(-\varepsilon^2LY_i+f(Y_i)\big)
 =U^n+\tau \sum_{j<i}a_{ij}ML\big(-\varepsilon^2LY_j+f(Y_j)\big).
\]
We use the Newton's method to solve the problem.


We compute the discrete energy and the discrete mass as follows,
\[
 E_N(U)=\Delta x\Delta y\left(-\tfrac{\varepsilon^2}{2}\langle U,LU\rangle_{\ell^2}+\sum_{jk}F(U_{jk})\right),
 \qquad m_N(U)=\Delta x\Delta y\sum_{jk}U_{jk}.
\]
Figure~\ref{fig:ch2d-newseed-solutions} shows phase separation and coarsening. 
Figures~\ref{fig:ch2d-newseed-energy} and \ref{fig:ch2d-newseed-mass} display the evolution of the discrete energy and the total mass. We can see that the energy decays and the mass is conserved.

\begin{figure}[htbp]
\centering
\includegraphics[width=0.94\textwidth,height=0.78\textheight,keepaspectratio]{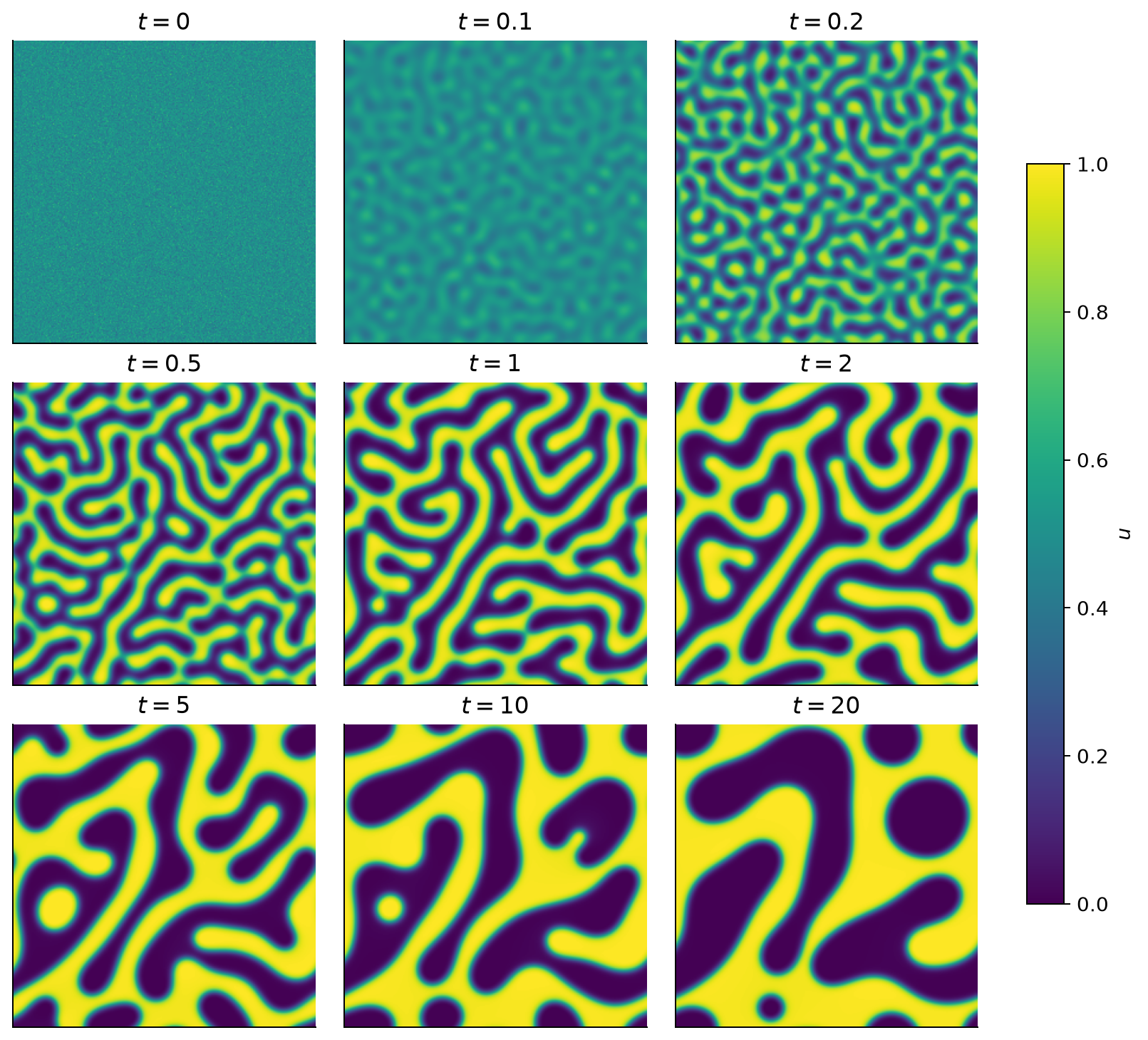}
\caption{\revred{Cahn--Hilliard snapshots at $t=0,0.1,0.2,0.5,1,2,5,10,20$ from the reproducible DIRK4 run.}}
\label{fig:ch2d-newseed-solutions}
\end{figure}
\begin{figure}[htbp]
\centering
\includegraphics[width=0.8\textwidth]{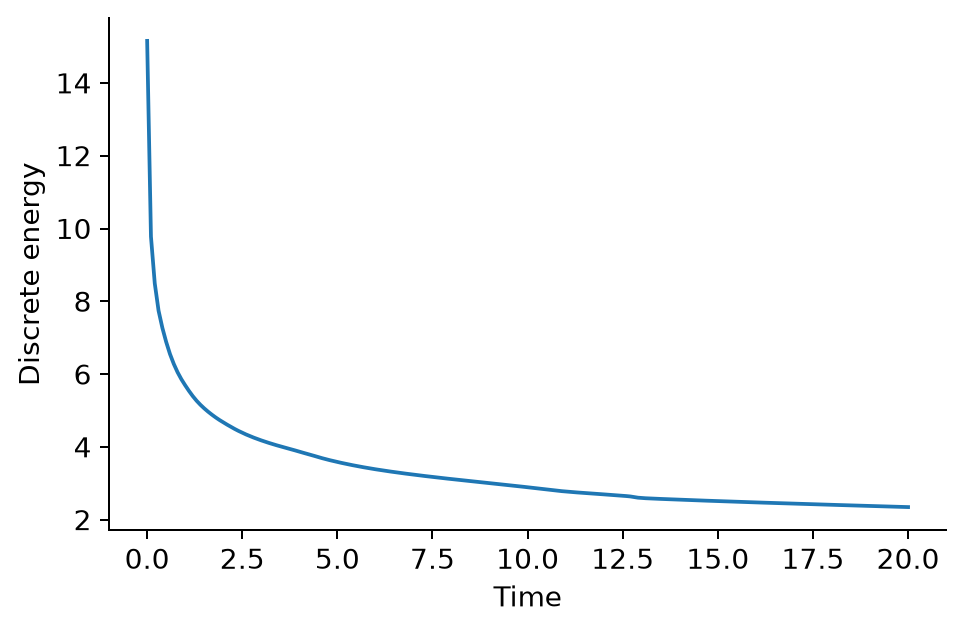}
\caption{\revred{Discrete energy in the two-dimensional Cahn--Hilliard experiment.}}
\label{fig:ch2d-newseed-energy}
\end{figure}
\begin{figure}[htbp]
\centering
\includegraphics[width=0.75\textwidth]{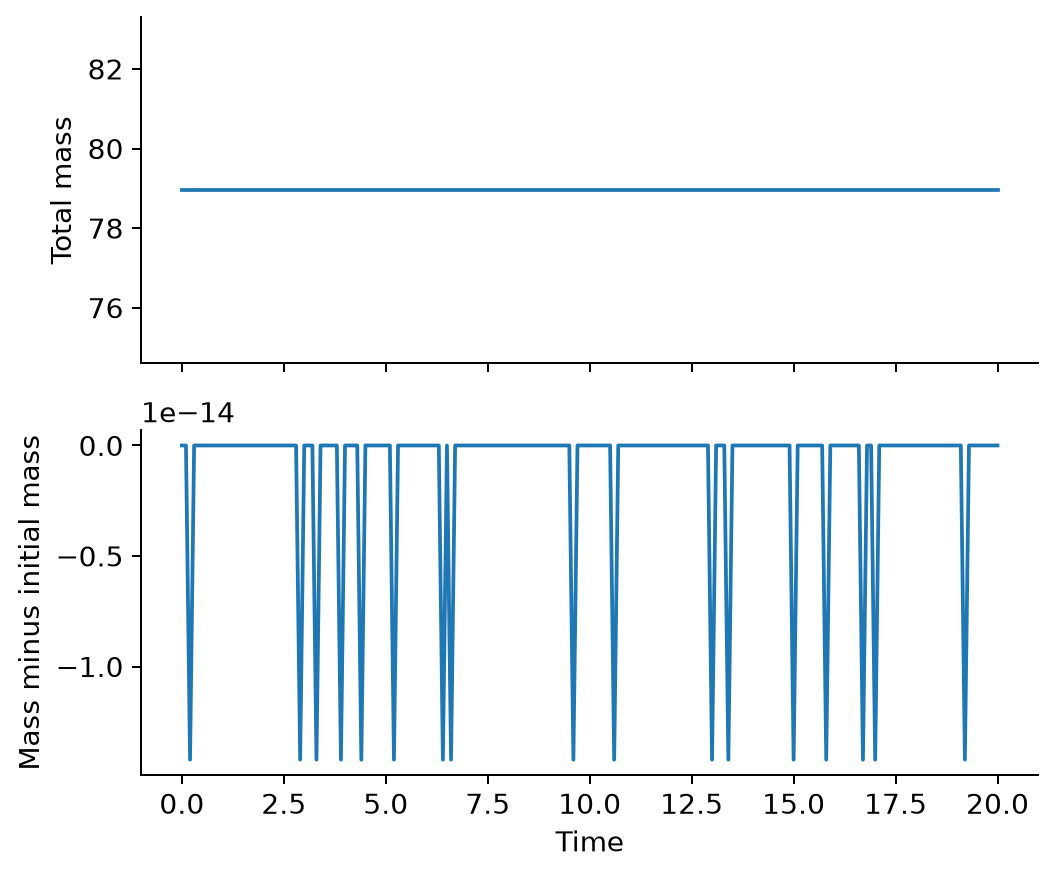}
\caption{\revred{Total discrete mass (top) and deviation from its initial value (bottom).}}
\label{fig:ch2d-newseed-mass}
\end{figure}

\end{numericalrevision}

\section{Conclusions}
\rev{We have developed an Onsager variational framework for structure preserving time discretizations of dissipative systems. Suitable discretizations of the rate of change of the energy and the dissipation functional recover several widely used methods, including Euler, convex-splitting, stabilized, SAV, IEQ, and DVD schemes. The common variational formulation also provides a unified approach to their energy stability analysis. We have extended this framework to BDF-type and RK-type schemes, which can be combined with the first-order techniques discussed above.}
\rev{For DIRK schemes, the multistage variational formulation yields a sufficient condition for energy stability. Combining this condition with the classical RK order conditions allows us to construct new energy-stable schemes of orders two, three, and four. The same approach can be used to construct higher-order schemes. Numerical experiments illustrate the predicted convergence rates and the energy dissipation and mass conservation properties.}

\rev{The present analysis focuses on temporal discretization. The variational formulation also provides a natural starting point for spatial approximations, including standard numerical methods and neural-network approximations. In the latter case, the variational functional provides a natural loss function. A detailed investigation of spatial discretization is left for future work.}
\section*{Acknowledgments}
The work is partially supported by the NSFC projects (Nos. 12625117, 12371415) and by the Natural Science Foundation of Beijing Municipality (No. Z240001). 
\rev{During the preparation of this work, the author used AI tools, including DeepSeek, to assist with literature searches, algorithm implementation, and improvements to the English and readability of the manuscript. The author takes responsibility for all content in the paper.}

\bibliographystyle{plain} 
\bibliography{onsager}
\end{document}